\documentclass[12pt,a4paper]{article}
\usepackage{amsmath,amssymb,amsthm}
\newif\iflinks
\IfFileExists{hyperref.sty}{\linkstrue}{\linksfalse}
\iflinks
  \usepackage[colorlinks=true,linkcolor=blue,citecolor=blue,urlcolor=blue]{hyperref}
\else
  \newcommand{\href}[2]{#2}
\fi
\newcommand{\Z}{\mathbb Z}
\newcommand{\OO}{\mathcal O}
\newcommand{\pp}{\mathfrak p}
\newcommand{\qq}{\mathfrak q}
\newcommand{\ind}{\mathbf1}
\newcommand{\T}{\mathcal T}
\DeclareMathOperator{\Pic}{Pic}
\DeclareMathOperator{\Norm}{N}
\newcommand{\Q}{\mathbb Q}
\newcommand{\Gal}{\operatorname{Gal}}
\newcommand{\HH}{\mathbb H}

\DeclareMathOperator{\sgn}{sgn}
\newtheorem{theorem}{Theorem}[section]
\newtheorem{proposition}[theorem]{Proposition}
\newtheorem{corollary}[theorem]{Corollary}
\newtheorem{lemma}[theorem]{Lemma}
\theoremstyle{definition}
\newtheorem{definition}[theorem]{Definition}
\newtheorem{remark}[theorem]{Remark}
\theoremstyle{plain}
\newtheorem*{main}{Theorem A}
\newtheorem*{sharpbound}{Theorem B}
\newtheorem*{avg}{Theorem C}
\newtheorem*{six}{Theorem D}
\newtheorem*{parity}{Theorem E}
\newtheorem*{distlaw}{Theorem F}
\newtheorem*{two}{Corollary}
\newtheorem{fieldstep}[theorem]{Lemma}
\title{Self-quotients of complex elliptic curves of squarefree degree and the distribution of class-number corrections}
\author{Radu Gaba}
\date{}
\begin{document}
\maketitle
\begin{abstract}
We count isomorphism classes of complex elliptic curves admitting a self-quotient of squarefree degree $mq$, where $q$ is prime. The Kronecker--Hurwitz sum counts kernels with multiplicity. We recover the number of distinct curves by separating conjugation-fixed ideals and repeated classes of ideals of norm $m$. The latter correction uses only orders of absolute discriminant at most $4m^2-1$, and this bound is attained for every squarefree $m>1$. We compute the mean correction over primes $q$. In degree $6q$ seven binary quadratic forms determine the correction. Its limiting distribution has mean $7/2$ and variance $71/4$. Every prediction of its parity from a fixed congruence modulus has error density at least $1/6$, and this bound is optimal.
\end{abstract}
\section{Introduction}
How many complex elliptic curves $E$, up to isomorphism, admit a subgroup $C$ of order $s$ with $E/C\simeq E$? For squarefree $s>1$ all such subgroups are cyclic. Denote the answer by $N_1(s)$. Even at prime degree a curve may carry two kernels. At degree $1330$, each of the three curves with endomorphism ring of discriminant $-31$ carries six. The problem is to remove these multiplicities without computing every admissible order anew.

\subsection{Main results}
Write $s=mq$ with $q$ any prime divisor of $s$. Let $h(D)$ denote the proper class number of the imaginary quadratic order of discriminant $D$, extended by zero to invalid discriminants. Theorem A in Section~\ref{sec:square} gives
\[
 N_1(mq)=\sum_{\substack{d\mid mq\\d>\sqrt{mq}}}d+
 \frac{h(-4mq)+h(-mq)+\ind_{\{mq=2\}}}{2}-C_m(q).
\]
The divisor sum is half the strict Kronecker--Hurwitz sum. The numerator in the second term counts curves with a single kernel. The last term removes the excess from curves with four or more kernels.

For an order of conductor prime to $m$, let $L_{D,m}(A)$ count integral ideals of norm $m$ in the proper class $A$. Write $\T_m$ for the discriminants for which some class occurs at least twice. For primes $q$ outside a finite set the correction is
\[
 C_m(q)=\sum_{\substack{D\in\T_m\\ q\ {\rm split\ in}\ \Q(\sqrt D)}}
 h(D)\max\{L_{D,m}([\qq])-1,0\},
\]
where $\qq$ is either prime above $q$. Theorem A includes the exceptional primes. Theorem B proves that $\max_{D\in\T_m}|D|=4m^2-1$ for $m>1$ and that the extremal order contributes on a set of positive prime density. Theorem C gives the prime mean
\[
 \frac12\sum_{D\in\T_m}\sum_A\max\{L_{D,m}(A)-1,0\}.
\]
Thus a single finite table for $m$ gives both the correction and its mean.

For $m=2$ the correction depends only on $q$ modulo $105$. For $m=6$, Theorems D and E give seven representing forms and the sharp lower bound $1/6$ for the error density of any congruence rule for parity. Theorem F determines the entire distribution. With $B_{d,w}(z)=1+(z^w-1)/d$, its probability generating polynomial is
\[
 B_{2,1}(z)B_{6,3}(z)B_{20,10}(z)^2
 \frac{1+B_{2,2}(z)^2B_{8,8}(z)}2 .
\]
The last factor records a dependence arising from the common subfield $\Q(\sqrt5)$.
In particular, the limiting distribution satisfies
\[
 \mathbb E(C_6)=\frac72,\qquad \operatorname{Var}(C_6)=\frac{71}4.
\]
Moreover,
\[
 \operatorname{dens}\{q:C_6(q)=0\}=\frac{4693}{20480},\qquad
 \operatorname{dens}\{q:C_6(q)=36\}=\frac1{307200}.
\]
Thus the correction vanishes for a positive proportion of primes, while its maximal value is attained on a set of positive but considerably smaller density.
\subsection{Relation to earlier work}
For squarefree $s>1$ the degree of the radical of the diagonal modular polynomial $\Phi_s(X,X)$ equals $N_1(s)$. Indeed the roots are exactly the $j$-invariants with a cyclic self-isogeny of degree $s$. The classical diagonal factorization in weighted class polynomials \cite[Section 3, (8)--(11)]{Zagier} already encodes the multiplicities. Grouping by primitive discriminant gives the number of principal ideals of norm $s$ as the exponent of the corresponding monic ring class polynomial. The unit calculation in Section~\ref{sec:square} explains this normalization.

%% The direct enumeration by admissible discriminants is given in \cite[Theorem 4.3]{Gaba}.
%%
%The classification of complex elliptic curves admitting
%cyclic self-quotients, together with the corresponding
%algorithms, was studied by Canepa and Gaba in
%\cite{CG2014}. This classification was subsequently
%extended to subgroups which are not necessarily cyclic
%in \cite{CG2019}. A class-number reformulation of these
%classification results, yielding a direct enumeration
%by admissible quadratic order discriminants, was
%established in \cite[Theorem~4.3]{Gaba}.
%
%The present work builds upon these results by
%investigating the multiplicities arising in the
%Kronecker--Hurwitz relation and the arithmetic
%distribution of the resulting correction terms
%for squarefree degrees.

The classification of complex elliptic curves admitting
cyclic self-quotients was studied in \cite{CG2014}
and subsequently extended to arbitrary finite subgroups
in \cite{CG2019}. The computational complexity of the
corresponding classification algorithms was investigated
and improved in \cite{CGO2022}. A class-number
reformulation of these classification results was
established in \cite[Theorem~4.3]{Gaba}.

The present paper investigates the arithmetic structure
of the multiplicities occurring in the Kronecker--Hurwitz
relation, their reduction to finitely many quadratic
orders, and the distribution of the resulting correction
terms over the primes.

For an odd prime $p$, the occurrence of elements of norm $p^2$ is also central to Weber's criterion for repeated roots, as presented by Nakata \cite[Proposition 1.2 and Theorem 1.4]{Nakata}. That work studies the discriminant in the second variable of a modular equation and also treats the diagonal at $p^2$ \cite[Proposition 3.1]{Nakata}. Here the quantity sought is the degree of the radical on the diagonal at squarefree level $mq$. We use collisions among ideal classes at the fixed norm $m$ to compute the loss of degree and study its variation with $q$.

Sections~2--7 record the class-number and matrix formulas with prescribed kernel type. At level one fixing the Smith invariants selects a double coset. The right-coset identities below follow by restriction and scaling from Popa and Zagier \cite{PZ}. The additional counting step begins in Section~\ref{sec:square}. Sections~\ref{sec:mean}--\ref{sec:law} study the variation over primes using the classical correspondence between form classes and Frobenius classes \cite{Cox,Voight}. Section~\ref{sec:checks} gives computational checks.
\paragraph{Counting conventions.}
An isomorphism of elliptic curves preserves the origin. A kernel is an actual subgroup of a fixed curve. We count two different subgroups separately even if an automorphism carries one to the other. In contrast, the assertion that a subgroup exists is invariant under isomorphism of the underlying curves. Throughout the paper an ideal class means a proper ideal class, and conjugation of an ideal is induced by the nontrivial automorphism of its quadratic field.

To explain the distinction in the first paragraph, fix a complex curve $E$. Up to a nonzero constant the polynomial $\Phi_s(j(E),Y)$ is
\[
 \prod_{C}(Y-j(E/C)),
\]
where $C$ ranges over cyclic subgroups of order $s$. This product tests the existence of a self-quotient by substituting $Y=j(E)$. The substitution alone does not compute the order of vanishing when both variables move on the diagonal. For this multiplicity one uses the diagonal factorization cited above. Our proof of the counting formula works directly with the subgroups and uses only the class-number identity. In particular it does not require an assumption about the transversality of the modular correspondence along the diagonal.
\section{Quadratic orders and class numbers}
An order discriminant is an integer $D<0$ congruent to $0$ or $1$ modulo four. Take $\sqrt D$ with positive imaginary part. Put
\begin{equation}
 \epsilon_D=D\bmod4,\quad \omega_D=(\epsilon_D+\sqrt D)/2,\quad
 \OO_D=\Z+\Z\omega_D,\quad q_D=(\epsilon_D-D)/4 .
\end{equation}
The conductor $f_D$ is the index in the maximal order. We have
\begin{equation}
 Q_D(x,y)=\Norm(x+y\omega_D)=x^2+\epsilon_Dxy+q_Dy^2.
\end{equation}
Write $[a,b,c]$ for $aX^2+bXY+cY^2$. Proper equivalence uses $\mathrm{SL}_2(\Z)$. A primitive form has $\gcd(a,b,c)=1$. For positive definite forms we take reduced representatives with $|b|\le a\le c$ and $b\ge0$ if $|b|=a$ or $a=c$.

The reduction inequalities give a finite computation. Indeed
\[
 |D|=4ac-b^2\ge 4a^2-a^2=3a^2 .
\]
For each $1\le a\le\lfloor\sqrt{|D|/3}\rfloor$ it suffices to test
$-a<b\le a$ and put $c=(b^2-D)/(4a)$. We require $c$ integral, $c\ge a$ and $\gcd(a,b,c)=1$. If $c=a$, discard negative $b$. The convention on the line $|b|=a$ identifies a translated pair of roots, while on the arc $a=c$ the two roots are related by inversion. In terms of
\[
 \tau=\frac{-b+\sqrt D}{2a},
 \qquad \Re\tau=-\frac b{2a},\qquad |\tau|^2=\frac ca,
\]
these are precisely the boundary identifications in the standard modular fundamental domain. We will also use a closed domain with fractional boundary weights. The two conventions serve different purposes.

\begin{proposition}[Classical CM parametrization]
The primitive positive definite form classes of discriminant $D$, the group $\Pic(\OO_D)$ of proper invertible ideal classes, and the complex isomorphism classes of elliptic curves with endomorphism ring $\OO_D$ are in bijection. Each set has cardinality $h(D)$.
\end{proposition}
\begin{proof}
We recall the lattice argument to specify the order, including when $D$ is nonfundamental. For a primitive form $[a,b,c]$, put
\[
 \eta=\frac{-b+\sqrt D}{2},\qquad I=\Z a+\Z\eta.
\]
Since $\eta-\omega_D\in\Z$ and $\eta^2=-b\eta-ac$, multiplication by $\OO_D$ preserves $I$. Its index in $\OO_D$ is $a$. The generators of $I\bar I$ give
\[
 I\bar I=a(a,\eta,\bar\eta,c)=a\OO_D .
\]
Indeed the ideal in parentheses contains $a,c$ and $-b=\eta+\bar\eta$, which generate the unit ideal over $\Z$. It follows that $I$ is invertible. If $\lambda I\subset I$, multiplication by $I^{-1}$ gives $\lambda\OO_D\subset\OO_D$. Its multiplier ring is therefore exactly $\OO_D$.

Conversely, an oriented lattice basis, after scaling, has the form $1,\tau$ with $\Im\tau>0$. If the multiplier ring contains a nonreal element $\lambda$, write
\[
 \lambda=r+s\tau,\qquad \lambda\tau=u+v\tau
 \qquad(r,s,u,v\in\Z).
\]
Here $s\ne0$, so $\tau$ satisfies a quadratic equation over $\Q$. Clearing common factors and choosing positive leading coefficient gives a unique primitive relation $a\tau^2+b\tau+c=0$. The lattice is homothetic to the ideal just constructed. Its multiplier ring consequently has discriminant $b^2-4ac$, which must equal the prescribed $D$.

A change of oriented basis acts by a matrix of determinant one on the ratio of the two periods. Conversely a fractional linear change with such a matrix gives a homothetic lattice after multiplication by the denominator. This is the proper form--ideal correspondence of \cite[Section 7]{Cox}. Homotheties between ideals in the same quadratic field have scalar in that field, as one sees by taking the ratio of two corresponding nonzero elements. Thus ideal-class equivalence agrees with lattice homothety. Finally complex uniformization identifies homothety classes with isomorphism classes of curves \cite[Chapter II]{Silverman}.
\end{proof}
Put $w_D=|\OO_D^\times|/2$, equal to $3,2,1$ for $D=-3,-4,D<-4$, respectively. For $r>0$ the Hurwitz class number is
\begin{equation}
 H(r)=\sum_{\substack{k>0,\ k^2\mid r\\-r/k^2\ {\rm order\ discriminant}}}
 \frac{h(-r/k^2)}{w_{-r/k^2}},\qquad H(0)=-1/12 .
\end{equation}
Indeed, division by the content $k$ of a form gives its primitive part with the same stabilizer in $\mathrm{PSL}_2(\Z)$.
More explicitly, a positive definite integral form of discriminant $-r$ has a unique expression $kQ$ with $k>0$ and $Q$ primitive. Integral substitutions of determinant one preserve $k$, since both the substitution and its inverse express the new coefficients as integral combinations of the old coefficients. Now
\[
 \operatorname{disc}(kQ)=k^2\operatorname{disc}(Q),
 \qquad
 (kQ)\circ U=kQ\ \Longleftrightarrow\ Q\circ U=Q .
\]
Under uniformization the automorphisms fixing the origin are the units of the multiplier ring. Passing to the projective modular group identifies the two units $1,-1$. Thus a primitive class contributes the reciprocal of $w_D$. For example, the discriminant $-12$ has a primitive contribution of one and an imprimitive contribution from $-3$ of one third. This explains why $H(12)=4/3$ whereas $h(-12)=1$. The value at zero is a separate convention used for the endpoints of the trace sum.

\section{Kernel invariants}
\begin{lemma}[Kernel invariant factors {\cite[Lemma 3.1]{Gaba}}]
On $\mathbb C/\OO_D$, multiplication by $\beta=x+y\omega_D$ of norm $n>0$ has kernel
\begin{equation}
 \Z/g\Z\oplus\Z/(n/g)\Z,\qquad g=\gcd(x,y).
\end{equation}
\end{lemma}
\begin{proof}
The kernel consists of classes of $z$ with $\beta z\in\OO_D$. Multiplication by $\beta$ induces the isomorphism
\[
 \beta^{-1}\OO_D/\OO_D\longrightarrow\OO_D/\beta\OO_D,
 \qquad z+\OO_D\longmapsto\beta z+\beta\OO_D.
\]
It is well defined since adding a lattice vector changes the image by an element of $\beta\OO_D$. Division by $\beta$ defines the inverse. The relation $\omega_D^2=\epsilon_D\omega_D-q_D$ gives the columns
\[
 \beta\cdot1=x+y\omega_D,\qquad
 \beta\omega_D=-q_Dy+(x+\epsilon_Dy)\omega_D .
\]
The multiplication matrix and its determinant are consequently
\[
 B=\begin{pmatrix}x&-q_Dy\\y&x+\epsilon_Dy\end{pmatrix},
 \qquad
 \det B=x^2+\epsilon_Dxy+q_Dy^2=n .
\]
The first column shows that every common divisor of the entries divides $x$ and $y$. Conversely a common divisor of $x,y$ divides the entire matrix. For a nonsingular integral two by two matrix, the Smith diagonal $d_1,d_2$ with $d_1\mid d_2$ satisfies $d_1=\gcd(B_{ij})$ and $d_1d_2=|\det B|$. These equalities follow because unimodular operations preserve both the entry ideal and the absolute determinant. Applying them to the cokernel gives (4), including the trivial first summand when $g=1$.

\end{proof}
\begin{proposition}[Independence of the ideal class {\cite[Proposition 3.3]{Gaba}}]
The same invariant factors occur for every curve with endomorphism ring $\OO_D$.
\end{proposition}
\begin{proof}
Let $\Lambda$ be a lattice with multiplier ring $\OO_D$ and let $B_\Lambda$ be the multiplication matrix of $\beta$ in any integral basis. For every integer $d>0$ one has the chain of equivalences
\[
\begin{aligned}
 d\mid (B_\Lambda)_{ij}\ \text{for all }i,j
 &\ \Longleftrightarrow\ \beta\Lambda\subseteq d\Lambda\\
 &\ \Longleftrightarrow\ (\beta/d)\Lambda\subseteq\Lambda\\
 &\ \Longleftrightarrow\ \beta/d\in\OO_D\\
 &\ \Longleftrightarrow\ d\mid x\ \text{and}\ d\mid y .
\end{aligned}
\]
The middle step uses the full multiplier ring. Merely knowing that an order acts on $\Lambda$ would give only one implication. The largest such $d$ is the first invariant. As a real linear transformation multiplication by $\beta$ scales area by $\beta\bar\beta$, so
\[
 [\Lambda:\beta\Lambda]=
 \frac{\operatorname{area}(\mathbb C/\beta\Lambda)}
      {\operatorname{area}(\mathbb C/\Lambda)}=n.
\]
The second invariant is therefore $n/g$ for every $\Lambda$. This argument requires no choice of a principal generator for the lattice ideal.
\end{proof}

\section{Distinct curves and weighted sums}
\begin{definition}
For $n>1$ and $g^2\mid n$ let $N_g(n)$ count isomorphism classes of complex elliptic curves admitting a subgroup of type $(g,n/g)$ with quotient isomorphic to the original curve.
\end{definition}
For $g^2<n$ put
\begin{equation}
 \mathcal D_{n,g}=\{D: Q_D(x,y)=n,\ \gcd(x,y)=g
                  \text{ for some }x,y\in\Z\}.
\end{equation}
Here and below $D$ ranges over order discriminants.
\begin{theorem}[Kernel-refined class-number formula]
For $g^2\mid n$ and $g^2<n$,
\begin{equation}
 N_g(n)=\sum_{D\in\mathcal D_{n,g}}h(D)=N_1(n/g^2).
\end{equation}
\end{theorem}
\begin{proof}
Write $\pi_C:E\to E/C$ for the quotient homomorphism. If $\iota:E/C\to E$ is an isomorphism, then $\iota\pi_C$ has kernel $C$ and degree $n$. Conversely an endomorphism with kernel $C$ factors through $\pi_C$. The induced homomorphism $E/C\to E$ has trivial kernel and degree one, hence is an isomorphism. In characteristic zero the degree equals the cardinality of the kernel.

If the multiplier is an integer $r$, the kernel is $(\Z/|r|\Z)^2$. Thus unequal factors exclude all integer multipliers. A real multiplier on a complex lattice is an integer, since its real matrix in any lattice basis is the scalar matrix. Every curve under consideration consequently has complex multiplication. By Proposition 3.2 the test in (5) holds either for all $h(D)$ curves with that ring or for none of them. Different discriminants correspond to different endomorphism rings. This proves the first equality, provided the sum is finite.

For a solution in (5), $y=0$ would force $g^2=x^2=n$, so $y\ne0$. Completing the square gives
\[
 4n=(2x+\epsilon_D y)^2+|D|y^2,\qquad 3\le |D|\le4n.
\]
Only finitely many discriminants can occur. Finally write $x=gx_0$ and $y=gy_0$. Homogeneity gives
\[
 Q_D(x_0,y_0)=n/g^2,\qquad \gcd(x_0,y_0)=1.
\]
Multiplying a primitive solution by $g$ reverses the construction. This proves equality of the two discriminant sets, hence the second equality in (6). The hypothesis $g^2<n$ guarantees that $n/g^2>1$.
\end{proof}
\begin{corollary}
For unequal invariant factors the general count is the sum of $h(D)$ over the union of the sets $\mathcal D_{n,g}$. If equal factors are allowed and $n$ is a square, every curve qualifies.
\end{corollary}
\begin{proof}
For a fixed $D$ membership in the union is equivalent to the existence of at least one permissible pair of factors. Proposition 3.2 applies separately to each such pair. The contribution of the order is therefore
\[
 h(D)\,\ind_{\{\exists\,g:\ g^2\mid n,\ g^2<n,\ D\in\mathcal D_{n,g}\}}.
\]
Replacing this indicator by a sum of indicators would count a curve once for every realized type. In the equal case $n=g^2$, the endomorphism $[g]$ supplies a quotient by $E[g]$ for every elliptic curve, independently of its endomorphism ring.
\end{proof}
For $t\in\Z$, $t^2<4n$ and $k>0$ retain only pairs for which $D=D_{t,k}=(t^2-4n)/k^2$ is an order discriminant. Put
\begin{equation}
 g(t,k)=\gcd\left(k,\frac{t-k\epsilon_D}{2}\right),\qquad
 H_{n,g}=\sum_{\substack{(t,k)\ {\rm retained}\\g(t,k)=g}}\frac{h(D_{t,k})}{w_{D_{t,k}}}.
\end{equation}
To check integrality in (7), reduce $t^2-k^2D=4n$ modulo four. If $D\equiv0\pmod4$, then $t$ is even. If $D\equiv1\pmod4$, then $t^2\equiv k^2\pmod4$, and $t,k$ have the same parity. Hence
\[
 \frac{t+k\sqrt D}{2}=
 \frac{t-k\epsilon_D}{2}+k\omega_D\in\OO_D .
\]
Its norm is $n$, so $g(t,k)^2\mid n$. Conversely a multiplier $x+y\omega_D$ of positive imaginary part yields $k=y>0$ and $t=2x+\epsilon_D y$. These constructions are inverse to each other. In particular a negative trace is retained and trace zero occurs only once for a fixed $k$.
\begin{proposition}[Kronecker--Hurwitz identity grouped by kernel type]
For every $n\ge1$,
\begin{equation}
 \sum_{g^2\mid n}H_{n,g}=\sum_{t^2<4n}H(4n-t^2)
 =\sum_{ad=n}\max(a,d)+\tfrac16\ind_{\{n\ {\rm square}\}}.
\end{equation}
\end{proposition}
\begin{proof}
For fixed $t$ in the strict range, (3) is a sum over exactly the retained $k$ in (7). The preceding parity calculation assigns a unique positive divisor $g$ with $g^2\mid n$ to each pair. The pairs partition without any assumption that their discriminants be distinct. Summing first over $g$ proves the first equality.

In our convention the classical Kronecker--Hurwitz formula \cite[Theorem 1]{PZ} reads
\[
 \sum_{t^2\le4n}H(4n-t^2)=\sum_{ad=n}\max(a,d).
\]
For nonsquare $n$ the strict and weak ranges coincide. For $n=r^2$ the weak range has the two additional integers $2r,-2r$, whose combined contribution is $2H(0)=-1/6$. Subtracting that contribution proves (8). All divisor pairs in this paper are positive and ordered.
\end{proof}
\begin{remark}
The indicator is one for squares and zero otherwise. The sum $H_{n,g}$ counts all retained pairs with stabilizer weights. In (6) each discriminant occurs only once. The general count can be smaller than the sum of the $N_g(n)$ because a curve can admit more than one kernel type.
\end{remark}

\section{Right cosets and the full fundamental domain}
Let $\Gamma=\mathrm{PSL}_2(\Z)$ and $\mathcal M_n$ be integral matrices of determinant $n$ modulo sign. An elliptic matrix $M$ satisfies $(\operatorname{tr}M)^2<4n$ and has a unique fixed point $z_M\in\HH$. Put $\mathcal F=\{z\in\HH:|\Re z|\le1/2,\ |z|\ge1\}$. Let $\chi$ be the fraction of the full angle occupied locally by $\mathcal F$. It is one inside, zero outside, $1/2$ on smooth boundary arcs and $1/6$ at either corner.

For $K=M\Gamma$, let $\delta_K$ be the gcd of the bottom row and $\delta'_K=n/\delta_K$. The scalar coset condition is taken as false for nonsquare $n$. Popa and Zagier \cite[Theorem 2]{PZ} prove
\begin{equation}
 \sum_{\substack{M\in K\\M\ {\rm elliptic}}}\chi(z_M)
 =1+\sgn(\delta'_K-\delta_K)+\tfrac16\ind_{\{K=\sqrt n\Gamma\}} .
\end{equation}
\begin{definition}
For $M=\left(\begin{smallmatrix}a&b\\c&d\end{smallmatrix}\right)$ put $s(M)=\gcd(a,b,c,d)$ and $s(K)=s(M)$.
\end{definition}
\begin{lemma}
The integer $s(K)$ is well defined and $s(K)^2\mid n$.
\end{lemma}
\begin{proof}
Let $J(M)$ denote the ideal of $\Z$ generated by the four entries. For a unimodular integral matrix $U$, every entry of $MU$ belongs to $J(M)$ and hence $J(MU)\subseteq J(M)$. Applying the same argument to $(MU)U^{-1}$ gives the other inclusion. Changing the sign of the representative has no effect. The positive generator of $J(M)$ thus depends only on the coset. Writing $M=s(K)M_0$ with integral $M_0$ gives
\[
 n=s(K)^2\det M_0 .
\]
The same argument for the ideal generated by the bottom row shows that $\delta_K$ is also independent of the representative.
\end{proof}
\begin{theorem}[Restriction of the Popa--Zagier formula]
Let $s(K)=g$, $N=n/g^2$ and $K_0=g^{-1}K$. Then
\begin{equation}
 \sum_{\substack{M\in K\\M\ {\rm elliptic}}}\chi(z_M)
 =1+\sgn(\delta'_{K_0}-\delta_{K_0})+\tfrac16\ind_{\{K_0=\sqrt N\Gamma\}}.
\end{equation}
\end{theorem}
\begin{proof}
Division by $g$ takes every matrix in $K$ to an integral matrix. It commutes with the right action of $\Gamma$, so $K_0$ is one right coset of determinant $N$ and content one. Conversely each matrix in $K_0$ has exactly one multiple by $g$ in $K$, modulo the common sign convention. If $M=gM_0$, then
\[
 (\operatorname{tr}M)^2-4n
 =g^2\big((\operatorname{tr}M_0)^2-4N\big),
 \qquad Mz=M_0z .
\]
In the second equality the matrices act by fractional linear transformations. It follows that ellipticity and the weight of the fixed point are unchanged. Moreover
\[
 \delta_K=g\delta_{K_0},\qquad
 \delta'_K=\frac{g^2N}{g\delta_{K_0}}=g\delta'_{K_0}.
\]
The scalar coset condition scales in precisely the same way. Applying (9) at determinant $N$ yields (10).
\end{proof}
The right cosets of content $g$ have unique triangular representatives
\[
 g\begin{pmatrix}u&r\\0&v\end{pmatrix},
 \qquad uv=N,\quad 0\le r<u,\quad \gcd(u,r,v)=1 .
\]
For existence, let $(c_0,d_0)$ be the bottom row after dividing by $g$, and set $v=\gcd(c_0,d_0)$. Choose $x,y\in\Z$ with $c_0x+d_0y=v$. Right multiplication by
\[
 U=\begin{pmatrix}d_0/v&x\\-c_0/v&y\end{pmatrix}
\]
takes the bottom row to $(0,v)$ and has determinant one. The new upper left entry is necessarily $u=N/v>0$. Adding an integral multiple of the first column to the second gives $0\le r<u$. For uniqueness, two such representatives have the same $v$ and hence the same $u$. A determinant-one matrix fixing the row $(0,v)$ is upper unipotent, so it changes the upper right entry only by a multiple of $u$. The positivity convention absorbs the possible overall sign.

The condition that the scaled matrix have content one reduces to $\gcd(r,e)=1$, where $e=\gcd(u,v)$. Each residue class modulo $e$ occurs $u/e$ times in $0\le r<u$. This also works for $e=1$ with $\varphi(1)=1$. Consequently
\begin{equation}
 \#\{0\le r<u:(r,e)=1\}=u\varphi(e)/e .
\end{equation}
Write $W_g(n)$ for the sum on the left of (10) over these cosets.
\begin{corollary}
For $g^2\mid n$ and $N=n/g^2$,
\begin{equation}
 W_g(n)=\sum_{uv=N}\max(u,v)\frac{\varphi((u,v))}{(u,v)}
         +\tfrac16\ind_{\{N=1\}} .
\end{equation}
\end{corollary}
\begin{proof}
For the triangular representative one has $\delta_K=gv$ and $\delta'_K=gu$. Write $f(e)=\varphi(e)/e$. By (10) and (11) the first two terms on the right of (10), summed over the cosets, is
\[
 \sum_{uv=N} u f((u,v))(1+\sgn(u-v)).
\]
For $u>v$, the terms indexed by $(u,v)$ and $(v,u)$ add up to $2u f((u,v))$. This is precisely the contribution of the two ordered pairs to the sum with $\max(u,v)$. If $u=v$, the sign vanishes and each description gives the single term $u f(u)$.

The remaining term of (10) deserves separate attention. A scalar coset $\sqrt N\Gamma$ has content $\sqrt N$ whenever it exists. Since $K_0$ is primitive, this forces $\sqrt N=1$. Conversely, at $N=1$ there is exactly one right coset and it contains the identity. Its extra contribution is $1/6$, proving (12).
\end{proof}
\begin{remark}
For $g^2<n$ the scalar correction vanishes. For $N=1$ the strict elliptic weight is $7/6$. In all cases Lemma 7.5 below identifies
\begin{equation}
 W_g(n)=H_{n,g}.
\end{equation}
\end{remark}

\section{Examples of the two counts}
\paragraph{Degree seven.}
The distinct discriminants are $-28,-27,-24,-19,-12,-7,-3$. Only $-24$ has class number two, and the others have class number one. Thus $N_1(7)=8$ whereas $H_{7,1}=14$. The trace zero terms come from $-28$ and $-7$.
Here is the calculation of the weighted sum from the trace side. The last column is for one sign of the trace.
\begin{center}
\begin{tabular}{cclc}\hline
$|t|$&$28-t^2$&$(k,D)$&$H(28-t^2)$\\\hline
0&28&$(1,-28),(2,-7)$&$2$\\
1&27&$(1,-27),(3,-3)$&$4/3$\\
2&24&$(1,-24)$&$2$\\
3&19&$(1,-19)$&$1$\\
4&12&$(1,-12),(2,-3)$&$4/3$\\
5&3 &$(1,-3)$&$1/3$\\\hline
\end{tabular}
\end{center}
The sum is $2+2(4/3+2+1+4/3+1/3)=14$. In particular the three appearances of $-3$ at positive traces do not give three distinct curves. The two signs together give $6/3=2$ in the weighted sum for this order, and the unique curve of that discriminant contributes one to $N_1(7)$.
\paragraph{Degree twelve.}
For $g=1$ the pairs $u>v$ are $(12,1),(6,2),(4,3)$. Their contributions including the reversed pairs are $24,6,8$. For $g=2$ the reduced determinant is three. Thus $H_{12,1}=38$ and $H_{12,2}=6$.
In detail, for the pair $(6,2)$ the upper right entry is odd and there are three choices. Each contributes weight two. For $(12,1)$ and $(4,3)$ all residues are allowed. The reversed pairs have zero weight in (10). For $g=2$, the pair $(3,1)$ supplies three choices and hence weight six. On the other hand, the unrestricted divisor sum is
\[
 2(12+6+4)=44=38+6.
\]
Thus the imprimitive contribution at determinant twelve accounts for precisely the residues excluded by the primitivity condition.
\paragraph{Degree four.}
The pairs $(4,1),(1,4)$ contribute eight in total and $(2,2)$ contributes one. Thus $H_{4,1}=9$ and $H_{4,2}=7/6$. The latter weight concerns strictly elliptic matrices. Multiplication by two itself exists on every curve.
One can check the exceptional value without cosets. At determinant one the allowed traces are $-1,0,1$, so that
\[
 H_{1,1}=H(4)+2H(3)=\frac12+\frac23=\frac76.
\]
Scaling by two gives exactly the pairs of content two at determinant four. The unrestricted strict sum is $9+7/6=10+1/6$, as required by (8). This computation distinguishes the contribution of elliptic fixed points from the scalar term used to adjust the endpoint convention.

\section{Compatibility, half-domain weights and inversion}
\begin{lemma}[Compatibility of the two contents]
For elliptic $M$ choose the sign with $c>0$ and write $[c,d-a,-b]=k[A,B,C]$ with primitive part of discriminant $D$. Then $t=a+d$ satisfies $t^2-4n=k^2D$ and $s(M)=g(t,k)$.
\end{lemma}
\begin{proof}
The fixed-point equation of the fractional linear transformation is
\[
 cz^2+(d-a)z-b=0.
\]
If $c=0$ the discriminant would be $(a-d)^2\ge0$, contrary to ellipticity. Thus precisely one of the two representatives has $c>0$. The associated form is positive definite, since
\[
 (d-a)^2+4bc=(a+d)^2-4(ad-bc)=t^2-4n<0.
\]
Dividing by its positive content gives $D=B^2-4AC$ and $t^2-4n=k^2D$. Solving $d-a=kB$, $a+d=t$ recovers the matrix
\[
 M=\begin{pmatrix}(t-kB)/2&-kC\\kA&(t+kB)/2\end{pmatrix}
\]
with integral entries. To compute its content, replace $d$ by $d-a$ when forming the gcd. This gives
\[
 \gcd(a,b,c,d)=\gcd(a,kC,kA,kB)=\gcd(a,k).
\]
The second equality uses $\gcd(A,B,C)=1$, even if the three coefficients are not pairwise coprime. Since $D\equiv B^2\pmod4$, one has $B\equiv\epsilon_D\pmod2$. Consequently
\[
 a-\frac{t-k\epsilon_D}{2}
    =k\,\frac{\epsilon_D-B}{2}\in k\Z .
\]
Replacing $a$ by the second entry in this difference leaves its gcd with $k$ unchanged, as desired.
\end{proof}
\begin{theorem}[Kernel-refined Kronecker--Hurwitz relation]
For $N=n/g^2$ one has
\[
 H_{n,g}=\sum_{uv=N}\max(u,v)\frac{\varphi((u,v))}{(u,v)}
       +\tfrac16\ind_{\{N=1\}}.
\]
\end{theorem}
\begin{proof}
Lemma 7.5 below identifies the left side with the weighted sum over matrices of content $g$. Its proof uses Lemma 7.1 and the geometry of the fundamental domain, independently of this theorem. Corollary 5.4 evaluates that matrix sum. A second proof, which avoids the matrix calculation, is given by Propositions 7.8 and 7.10 and Corollary 7.9.
\end{proof}
Let $\mathcal F^-=\mathcal F\cap\{\Re z\le0\}$ and $\xi=(-1+i\sqrt3)/2$. Following \cite{PZ}, put
\[
 \chi^-(z)=\begin{cases}
 1&z\in\operatorname{int}\mathcal F^-,\\
 1/2&z\in\partial\mathcal F^-\setminus\{i,\xi\},\\
 1/4&z=i,\\
 1/6&z=\xi,\\
 0&z\notin\mathcal F^-,
 \end{cases}
 \quad
 \alpha(M)=\begin{cases}
 \chi^-(z_M)&M\text{ elliptic},\\
 -1/12&M\text{ scalar},\\
 0&\text{otherwise}.
 \end{cases}
\]
Let $W_g^-(n)$ sum $\chi^-(z_M)$ over elliptic $M\in\mathcal M_n$ of content $g$ and $A_g^-(n)$ sum $\alpha(M)$ over all matrices of that content.
\begin{theorem}[Half-domain identity]
For $N=n/g^2$,
\[
 A_g^-(n)=\frac12\sum_{uv=N}u\frac{\varphi((u,v))}{(u,v)}
 (1+\sgn(u-v)),\qquad
 W_g^-(n)=A_g^-(n)+\tfrac1{12}\ind_{\{N=1\}} .
\]
\end{theorem}
\begin{proof}
Let $\iota(z)=-\bar z$ and let $J=\operatorname{diag}(-1,1)$. Then
\[
 \iota(Mz)=(JMJ^{-1})\iota(z),\qquad
 JMJ^{-1}=\begin{pmatrix}a&-b\\-c&d\end{pmatrix}.
\]
This involution preserves the determinant, trace and content and takes the upper half-plane fixed point to its reflection. At every $z\in\HH$,
\[
 \chi^-(z)+\chi^-(\iota(z))=\chi(z).
\]
Off the imaginary axis this follows from reflection of the two halves. Above $i$ on the axis it reads $1/2+1/2=1$, and at $i$ it reads $1/4+1/4=1/2$. At each elliptic corner one term is $1/6$ and the other is zero. Summing and reindexing by the involution gives $2W_g^-(n)=W_g(n)$.

The only scalar matrix modulo sign has the form $\sqrt n\,I$ and exists only when $n$ is square. Its content equals $g$ precisely when $N=1$. Hence
\[
 A_g^-(n)=\frac12 W_g(n)-\frac1{12}\ind_{\{N=1\}}.
\]
Upon inserting (12) the two exceptional terms cancel. Pairing $(u,v)$ and $(v,u)$ as in Corollary 5.4 gives the asserted expression.
\end{proof}
\begin{remark}
Summing over $g^2\mid n$ gives the unrestricted half-domain formula. Reflection pairs the two halves within each content, even when it changes the right coset.
\end{remark}
\begin{lemma}[Compatibility of the weighted correspondence]
For every $g^2\mid n$ one has $W_g(n)=H_{n,g}$.
\end{lemma}
\begin{proof}
Fix a retained pair $(t,k)$ and set $D=(t^2-4n)/k^2$. We first keep all primitive positive definite forms of discriminant $D$, without taking proper equivalence classes. Given one such form $[A,B,C]$, let $M$ be the matrix of Lemma 7.1. The parity calculation after (7) and the equality $B\equiv\epsilon_D\pmod2$ ensure that its diagonal entries are integral. Its determinant is
\[
 \frac{t^2-k^2B^2}{4}+k^2AC
 =\frac{t^2-k^2D}{4}=n.
\]
Its lower left entry is positive and its associated form is $k[A,B,C]$. Conversely the chosen sign of each elliptic matrix determines its trace, the content of its associated form and the primitive form itself. The two operations are inverse. The content condition on matrices is by Lemma 7.1 exactly $g(t,k)=g$.

It remains to pass from all forms to classes with the correct weights. The root is
\[
 z_M=\frac{-B+\sqrt D}{2A}.
\]
Its primitive integral quadratic equation with positive leading coefficient is unique, so distinct primitive forms do not yield the same root. Under proper substitution the root runs over the modular orbit. A sum over this orbit counts distinct points, rather than all matrices effecting the substitutions. In particular a stabilizer does not supply extra copies of a point.

Reduction of a primitive form places its root in $\mathcal F$. The identifications of the closed domain give the following exhaustive possibilities.
\begin{center}
\begin{tabular}{lcc}\hline
Location in the closed domain&Distinct roots&Total weight\\\hline
Interior&1&$1$\\
Vertical sides away from corners&2&$2\cdot1/2$\\
Circular arc away from $i$ and corners&2&$2\cdot1/2$\\
$i$&1&$1/2$\\
Two corners&2&$2\cdot1/6$\\\hline
\end{tabular}
\end{center}
The exceptional primitive equations are $X^2+1=0$ at $i$ and $X^2\pm X+1=0$ at the corners, of discriminants $-4$ and $-3$. Every row therefore gives $1/w_D$. Multiplying by $h(D)$ evaluates the contribution of the retained pair. There are finitely many pairs, since $|t|<2\sqrt n$ and $3k^2\le4n-t^2$. Summing their weights proves (13).
\end{proof}
\begin{theorem}[Half-domain formula on a right coset]
For the coset represented by $g\left(\begin{smallmatrix}u&r\\0&v\end{smallmatrix}\right)$ one has
$\sum_{M\in K}\alpha(M)=(1+\sgn(u-v))/2$.
\end{theorem}
\begin{proof}
The elements of $K$ have unique expressions modulo sign as the chosen representative times $\gamma\in\Gamma$. Divide that representative by $gv$ to obtain
\[
 \begin{pmatrix}u/v&r/v\\0&1\end{pmatrix}.
\]
The function $\alpha$ is invariant under positive scaling, including at a scalar matrix. Theorem 3 of \cite{PZ} applies with $y=u/v>0$ and $x=r/v$ and gives $(1+\sgn(y-1))/2$. Since $v>0$, the signs of $y-1$ and $u-v$ agree. This proof works in one right coset and does not require the reflection of Theorem 7.3 to preserve that coset.
\end{proof}
\begin{corollary}[Half-domain divisor sum]
For $N=n/g^2$ we have \[A_g^-(n)=\frac12\sum_{uv=N}\max(u,v)\frac{\varphi((u,v))}{(u,v)}.\]
\end{corollary}
\begin{proof}
Sum Theorem 7.6 using (11) and interchange $u,v$ in the terms with $u<v$.
\end{proof}
\begin{proposition}[Primitive reduction and M\"obius inversion]
Write $U(n)=\sum_{t^2<4n}H(4n-t^2)$. Then
\[
 H_{n,g}=H_{N,1}=\sum_{e^2\mid N}\mu(e)U(N/e^2).
\]
\end{proposition}
\begin{proof}
Put $x=(t-k\epsilon_D)/2$. For a pair of content $g$, write $x=gx_0$ and $k=gk_0$ with $\gcd(x_0,k_0)=1$. Then
\[
 t=g(2x_0+\epsilon_D k_0)=gt_0,\qquad
 t_0^2-4N=k_0^2D .
\]
The strict trace inequality is preserved and the primitive pair has the same discriminant and weight. Multiplication by $g$ gives the inverse. In particular the square-divisibility condition on $n$ alone is insufficient to identify the relevant pairs without checking the coordinate gcd.

Writing $V(r)=H_{r,1}$, the partition in Proposition 4.4 gives $U(r)=\sum_{d^2\mid r}V(r/d^2)$. Inverting involves ordinary M\"obius inversion on the square divisors. Explicitly,
\[
\begin{aligned}
 \sum_{e^2\mid N}\mu(e)U(N/e^2)
 &=\sum_{e^2d^2\mid N}\mu(e)V(N/(ed)^2)\\
 &=\sum_{j^2\mid N}V(N/j^2)\sum_{e\mid j}\mu(e)=V(N).
\end{aligned}
\]
Only $j=1$ remains. The argument includes $N=1$, for which the primitive strict sum is $7/6$.
\end{proof}
\begin{corollary}
One has $H_{n,g}=\sum_{e^2\mid N}\mu(e)\sum_{ab=N/e^2}\max(a,b)+\ind_{\{N=1\}}/6$.
\end{corollary}
\begin{proof}
Insert (8) in the preceding inversion. The divisor sums give the first term. The remaining coefficient, before multiplication by $1/6$, is
\[
 \sum_{e^2\mid N}\mu(e)\ind_{\{N/e^2\ {\rm square}\}}.
\]
Removing a square leaves the parity of every prime exponent unchanged. If $N$ is nonsquare all the indicators vanish. If $N=r^2$ the sum is $\sum_{e\mid r}\mu(e)$, which equals one exactly for $r=1$.
\end{proof}
\begin{proposition}
The divisor sum in Corollary 7.9 equals the divisor sum in Theorem 7.2.
\end{proposition}
\begin{proof}
The correspondence $(e,a,b)\mapsto (u,v)=(ea,eb)$ has as inverse choices all $e\mid(u,v)$, with $a=u/e$ and $b=v/e$. Since $\max(a,b)=\max(u,v)/e$, the coefficient of $\max(u,v)$ is
\[
 \sum_{e\mid(u,v)}\frac{\mu(e)}e
 =\prod_{\ell\mid(u,v),\,\ell\ {\rm prime}}\left(1-\frac1\ell\right)
 =\frac{\varphi((u,v))}{(u,v)}.
\]
The product expansion uses only squarefree $e$. The scalar correction has already been evaluated in Corollary 7.9, completing the comparison.

\end{proof}
\begin{remark}
This gives a second derivation of Theorem 7.2 directly from the classical relation. Both derivations retain multiplicities.
\end{remark}

\section{Removing multiplicities in squarefree degree}\label{sec:square}
From now on $s>1$ is squarefree. Recall from (6) that $N_g(g^2s)=N_1(s)$. Every subgroup of order $s$ is cyclic. Write $\sigma_1(m)=\sum_{d\mid m}d$.
For an imaginary quadratic order $\OO_D$ of discriminant $D$, write $f_D$ for its conductor and $h(D)$ for its proper class number. Put $h(D)=0$ for invalid discriminants. Define
\[
 W(s)=\sum_{\substack{d\mid s\\d>\sqrt s}} d,\qquad
 S(s)=h(-4s)+h(-s)+\ind_{\{s=2\}}.
\]
Let $R_D(s)$ denote the number of principal integral ideals of norm $s$ in $\OO_D$, and set $x_+=\max(x,0)$. For $(m,f_D)=1$ write
\[
 L_{D,m}(A)=\#\{\mathfrak a\subseteq\OO_D:\Norm\mathfrak a=m,\
 [\mathfrak a]=A\},\qquad A\in\Pic(\OO_D).
\]
All such ideals are invertible. Let $\T_m$ consist of the order discriminants with $(m,f_D)=1$ for which some $L_{D,m}(A)\ge2$. This definition involves no variable prime $q$.

We recall two elementary facts about this notation. Write $K=\Q(\sqrt D)$, $\OO_K$ for its maximal order and $D_K$ for the field discriminant. Then
\[
 \OO_D=\Z+f_D\OO_K,\qquad D=f_D^2D_K.
\]
At a prime $\ell\nmid f_D$ the inclusion $\OO_D\subset\OO_K$ becomes an equality after localization at $\ell$, since the quotient is killed by $f_D$. Thus the prime ideals over $\ell$, their residue degrees and the prime powers in the factorization of an ideal supported there agree under extension and contraction. At every prime dividing $f_D$ an ideal of norm prime to $f_D$ is already the unit ideal locally. This explains the conductor qualification in the definition of $L_{D,m}$ and allows ordinary ideal factorization in all uses below \cite[Section 7]{Cox}.

For any such ideal $\mathfrak a$ we have
\[
 \mathfrak a\overline{\mathfrak a}
   =(\Norm\mathfrak a),\qquad
 [\overline{\mathfrak a}]=[\mathfrak a]^{-1}.
\]
The first identity follows by checking a prime ideal in each of the split, inert and ramified cases and using multiplicativity. Since conjugation is an involution preserving the norm, it induces a bijection between the sets counted by $L_{D,m}(A)$ and $L_{D,m}(A^{-1})$. In particular these two integers agree even if the classes differ.

\subsection{The counting formula}
\begin{main}
Let $s=mq>1$ be squarefree with $q$ prime. For every integer $g\ge1$,
\[
 \boxed{N_g(g^2s)=W(s)+\tfrac12 S(s)-C_m(q),\qquad
 C_m(q)=\sum_{D\in\T_m} h(D)c_{D,m}(q).}
\]
For $q\mid f_D$ or $q$ inert put $c_{D,m}(q)=0$. Otherwise choose $\qq$ above $q$ and put $a=L_{D,m}([\qq])$. Then
\[
 c_{D,m}(q)=
 \begin{cases}
 (a-1)_+ & q\text{ split},\\
 (\lfloor a/2\rfloor-1)_+ & q\text{ ramified}.
 \end{cases}
\]
For every $D\in\T_m$ there exists $d\mid m$, $d>1$, such that $\OO_D$ contains a primitive nonreal element of norm $d^2$. In particular $|D|\le4m^2-1$. If $q>m$ then $W(mq)=q\sigma_1(m)$.
\end{main}

The choice $q=P^+(s)$, the largest prime divisor, minimizes the bound. The assertion $q>m$ is an additional hypothesis only for the simplified main term. For fixed $m$ the correction is bounded independently of $q$, whereas $S(mq)$ still involves varying discriminants.

\begin{lemma}
For squarefree $s>1$,
\[
 N_1(s)=\sum_{D:R_D(s)>0}h(D),\qquad
 \sum_D h(D)R_D(s)=2W(s),\qquad
 \sum_{D:R_D(s)=1}h(D)=S(s).
\]
Every positive multiplicity other than one is even.
\end{lemma}
\begin{proof}
\emph{Step 1. Counting kernels on one fixed curve.}
Fix a lattice $\Lambda$ with endomorphism ring $\OO_D$. Its multipliers of norm $s$ give all self-quotient maps of degree $s$ after identifying the quotient with the original curve. Suppose that $\beta$ and $\beta'$ give the same kernel $C$. Both factor through $\pi_C$ with isomorphisms $\iota$ and $\iota'$ from $E/C$ to $E$. Hence
\[
 \beta'=(\iota'\iota^{-1})\beta,\qquad
 \iota'\iota^{-1}\in\operatorname{Aut}(E)=\OO_D^\times .
\]
Conversely multiplication of $\beta$ by a unit leaves its kernel fixed. Two nonzero generators give the same principal ideal precisely when they differ by a unit. The number of kernels on this particular curve is consequently $R_D(s)$, independent of the lattice class. As $s$ is nonsquare, no integer multiplication can occur. Proposition 2.1 gives $h(D)$ curves for every order with $R_D(s)>0$, proving the first assertion.

\emph{Step 2. From generators to the weighted sum.}
Every nonzero principal integral ideal of norm $s$ has $2w_D$ generators in the order. The unit action is free since $\beta\ne0$. All generators are nonreal, and negation pairs the two open half-planes. Exactly $w_D$ generators of each ideal belong to the upper half-plane. Therefore
\[
 \#\{(t,u)\in\Z\times\Z_{>0}:t^2-Du^2=4s\}
 =w_D R_D(s).
\]
Here a pair gives $(t+u\sqrt D)/2$, and the parity test following (7) proves integrality even for an order of even conductor. We are counting generators of ideals on the left. Complex conjugation need not preserve an individual ideal, which is why the pairing within each ideal uses negation.

Multiplying by $h(D)/w_D$ and summing gives
\[
 \sum_D h(D)R_D(s)=\sum_{t^2<4s}H(4s-t^2)
 =\sum_{ab=s}\max(a,b).
\]
Each $d\mid s$ above $\sqrt s$ appears as the larger entry of exactly two ordered pairs. There is no diagonal pair. The last expression is $2W(s)$.

\emph{Step 3. Excluding the conductor and classifying the choices.}
Suppose $\ell\mid(s,f_D)$ and write a generator as $\beta=b+f_D\gamma$ with $b\in\Z$ and $\gamma\in\OO_K$. Its norm satisfies
\[
 s=b^2+bf_D\operatorname{Tr}_{K/\Q}(\gamma)+
 f_D^2\Norm(\gamma)\equiv b^2\pmod\ell .
\]
Hence $\ell\mid b$. Every term on the right is then divisible by $\ell^2$, contradicting squarefreeness. This argument also applies to $\ell=2$.

We may now factor ideals away from the conductor. For each $\ell\mid s$, squarefreeness requires a single ideal of norm $\ell$. An inert prime has residue degree two and supplies none. At a ramified prime the unique choice is fixed by conjugation. At a split prime the two choices are interchanged. Thus, if there is any split factor, no ideal of norm $s$ equals its conjugate, by uniqueness of the prime ideal factorization. Conjugation preserves principality, so the principal ideals occur in pairs. In the absence of split factors there is at most one ideal, and it need not be principal. We have proved that $R_D(s)$ belongs to $\{0,1,2,4,6,\ldots\}$ and that $R_D(s)=1$ precisely when there exists a conjugation-fixed principal ideal of that norm.

\emph{Step 4. Identifying the fixed ideals.}
Suppose first that $D<-4$. If $(\beta)=(\bar\beta)$ then $\bar\beta=\pm\beta$. The positive sign would give a rational algebraic integer of nonsquare norm. With the negative sign one has
\[
 \beta^2=-\beta\bar\beta=-s,
\]
so the order contains $\sqrt{-s}$. Conversely this element generates a fixed ideal. The orders containing it correspond to the intermediate orders
\[
 \Z[\sqrt{-s}]\subseteq\OO_D\subseteq\OO_{\Q(\sqrt{-s})}.
\]
The first order has discriminant $-4s$. Its index in the maximal order is one unless $s\equiv3\pmod4$, in which case the index is two. Thus the only possible additional discriminant is $-s$, and the convention on invalid discriminants accounts for the other congruence classes.

For $D=-3$ or $-4$ the unit argument with signs alone is insufficient. Step 3 still shows that every prime factor must ramify. In the Eisenstein order this forces $s=3$, and $\sqrt{-3}$ already accounts for this order in $h(-s)$. In the Gaussian order we must have $s=2$, and $1+i$ generates the ramified prime. This latter order has discriminant $-4$, distinct from $-8$, and contributes one extra curve. Together the contributions are exactly $S(s)$.

\end{proof}

\begin{proof}[Proof of Theorem A]
\emph{The multiplicity correction.}
For each of the possible multiplicities $r=R_D(s)$, we claim that
\[
 \ind_{\{r>0\}}=\frac r2+\frac{\ind_{\{r=1\}}}{2}
                    -\big(\lfloor r/2\rfloor-1\big)_+ .
\]
Both sides vanish for $r=0$. For $r=1$ the first two terms add to one. For $r=2j$ with $j\ge1$ the right side is $j-(j-1)=1$. This last case explains why multiplicity two creates no excess and multiplicity six creates an excess of two. Multiplying by $h(D)$ and applying the three equalities in Lemma 8.1 gives
\[
 N_1(s)=W(s)+S(s)/2-
 \sum_D h(D)\bigl(\lfloor R_D(s)/2\rfloor-1\bigr)_+.
\]
\emph{Separating the distinguished prime.}
An order with $(f_D,mq)>1$ cannot contribute by Step 3 of the lemma. If $q$ is inert there is no ideal of the requisite norm. In the remaining cases unique factorization gives a bijection
\[
 \{\mathfrak b:\Norm\mathfrak b=mq\}
 \longleftrightarrow
 \{(\mathfrak a,\mathfrak q):
      \Norm\mathfrak a=m,\ \Norm\mathfrak q=q\},
 \qquad \mathfrak b=\mathfrak a\mathfrak q .
\]
The product is principal exactly when $[\mathfrak a]=[\mathfrak q]^{-1}$. When $q$ splits, denote one choice by $\qq$ and put $A=[\qq]$. The two prime ideals are distinct, even if they have the same class. The number of principal products is therefore
\[
 R_D(mq)=L_{D,m}(A^{-1})+L_{D,m}(A)=2L_{D,m}(A).
\]
In the ramified case there is a single choice, and $\qq^2=(q)$ implies $A^{-1}=A$. Hence $R_D(mq)=L_{D,m}(A)$. Substituting these two values gives exactly the two cases for $c_{D,m}(q)$. The split case is independent of which prime was selected. If every class at norm $m$ occurs at most once then both expressions vanish. Thus it suffices to sum over $\T_m$.

\emph{Bounding the discriminants.}
Take distinct integral ideals $\mathfrak a_1,\mathfrak a_2$ of norm $m$ with the same class. Write $\mathfrak c$ for the product of their common prime ideal factors. The rational primes dividing $m$ have exponent one in $m$, so there are no higher exponents to cancel. All ramified factors must be common. At every remaining prime the two ideals have chosen opposite primes over a split rational prime. Thus
\[
 \mathfrak a_1=\mathfrak c\mathfrak b,\qquad
 \mathfrak a_2=\mathfrak c\bar{\mathfrak b},\qquad
 d=\Norm\mathfrak b=m/\Norm\mathfrak c>1 .
\]
The strict inequality follows from distinctness. The two remaining ideals are coprime. Cancelling $[\mathfrak c]$ in the class group gives
\[
 [\mathfrak b]=[\bar{\mathfrak b}]=[\mathfrak b]^{-1},
 \qquad \mathfrak b^2=(\gamma)
\]
for some $\gamma\in\OO_D$, with $\Norm\gamma=d^2$. Note that  the generator belongs to the order because the ideal is integral.

If a rational prime $\ell$ divided both coordinates of $\gamma$, then $\gamma/\ell$ would lie in $\OO_D$ and $\ell^2\mid d^2$. Thus $\ell\mid d$. But the ideal $(\ell)$ contains both primes over $\ell$ in its factorization, and $\mathfrak b^2$ contains only the chosen one. This contradicts divisibility by $(\ell)$. Hence the generator is primitive.

The ideals $\mathfrak b^2$ and $\bar{\mathfrak b}^{\,2}$ are distinct, since they are coprime and both have norm greater than one. Neither $\bar\gamma=\gamma$ nor $\bar\gamma=-\gamma$ is possible. In particular both the imaginary part and the trace are nonzero. After changing sign if necessary write $\gamma=(t+u\sqrt D)/2$ with $u\ge1$. Then
\[
 |D|\le |D|u^2=4d^2-t^2\le4d^2-1\le4m^2-1 .
\]
This proves finiteness. For fixed $m$ all multiplicities are bounded by the total numbers of norm-$m$ ideals in this finite list, so the correction is uniformly bounded in $q$.

Finally each divisor of $mq$ is either $e$ or $qe$ for $e\mid m$. If $q>m$ then $e\le m<\sqrt{mq}<q\le qe$. Summing the larger divisors gives $q\sigma_1(m)$.
\end{proof}

\paragraph{The two-prime case.}
For $m=p<q$ prime, a repeated class at norm $p$ means that $p$ splits and $[\pp]^2=1$. The repeated class occurs twice. Thus the correction is exactly the sum of $h(D)$ over orders in which both primes split away from the conductor and $[\pp]=[\qq]\in\Pic(\OO_D)[2]$. Here $W(pq)=pq+q$. This gives the two-prime formula, including the restriction $|D|<4p^2$.

Indeed, the only way to have two ideals of norm $p$ is to have the two primes $\pp$ and $\overline{\pp}$. Their classes coincide precisely when $[\pp]=[\pp]^{-1}$. If this happens, $L_{D,p}$ takes the value two at this class and zero elsewhere. The ramified formula of Theorem A then gives zero even at the repeated class. The split formula gives one exactly when $[\qq]=[\pp]$. This includes the identity class in the two-torsion group. No condition of exact order two should be imposed.

\begin{two}
For every odd prime $q$,
\[
 N_1(2q)=3q+\tfrac12 h(-8q)
 -\ind_{\{q\bmod7\in\{1,2,4\}\}}-2\ind_{\{q\bmod15\in\{2,8\}\}}.
\]
\end{two}
\begin{proof}
For $m=2$, Theorem A gives $|D|\le15$, and splitting of two away from the conductor requires $D\equiv1\pmod8$. This leaves $-7$ and $-15$. The reduction inequalities give the sole class $[1,1,2]$ at $-7$ and the two classes
\[
 Q_0=[1,1,4],\qquad Q_1=[2,1,2]
\]
at $-15$. In the first order every split prime has principal class. For odd primes $q\ne7$, quadratic reciprocity gives
\[
 \left(\frac{-7}{q}\right)=\left(\frac q7\right),
\]
and the nonzero squares modulo seven are $1,2,4$.

For $-15$, the principal form cannot represent two. Indeed $4Q_0(x,y)=(2x+y)^2+15y^2$ forces $y=0$ at value two, and $x^2=2$ is impossible. The other form represents two at $(1,0)$. Thus $Q_1$ is the repeated class we must test. For $q\nmid15$ the splitting condition is
\[
 \left(\frac{-15}{q}\right)=
 \left(\frac q3\right)\left(\frac q5\right)=1,
 \qquad q\bmod15\in\{1,2,4,8\}.
\]
Every such prime is represented by one of the two classes because an ideal of norm $q$ defines a form with leading coefficient $q$. To distinguish the classes, reduce the forms modulo five.
\[
 Q_0(x,y)\equiv(x+3y)^2,\qquad
 Q_1(x,y)\equiv2(x+4y)^2\pmod5.
\]
The second expression is a nonsquare whenever nonzero. Of the four split residues exactly $2,8$ are nonsquares modulo five. These are precisely the residues for $Q_1$. Ramified primes give zero for the affected order, as is also encoded by the indicated residue sets. Finally $W(2q)=3q$, $h(-2q)=0$ and $2q>2$. Substituting the class numbers one and two proves the formula.
\end{proof}

\subsection{The extremal discriminant}
\begin{sharpbound}
For every squarefree $m>1$,
$\max_{D\in\T_m}|D|=4m^2-1$.
Moreover the extremal order contributes positively to $C_m(q)$ for a positive density of primes $q$.
\end{sharpbound}
\begin{proof}
Theorem A gives the upper bound. For the reverse inequality put
\[
 D_*=1-4m^2,\qquad \gamma=\frac{1+\sqrt{D_*}}{2}.
\]
This is an order discriminant since $D_*<0$ and $D_*\equiv1\pmod4$. The relations
\[
 \gamma+\bar\gamma=1,\qquad
 \gamma\bar\gamma=m^2
\]
show simultaneously that the ideals $(\gamma)$ and $(\bar\gamma)$ are coprime and that their product is $(m)^2$. For $\ell\mid m$ we have $D_*\equiv1\pmod\ell$, so in particular $\ell\nmid f_{D_*}$. The equality $\OO_{D_*}=\Z[\gamma]$ gives
\[
 \OO_{D_*}/\ell\OO_{D_*}
 \simeq\mathbb F_\ell[X]/(X(X-1))
 \simeq\mathbb F_\ell\times\mathbb F_\ell .
\]
The two roots are distinct even for $\ell=2$. Thus each $\ell$ splits, and the reduction of $\gamma$ is zero in exactly one component. Denote the corresponding prime by $\pp_\ell$. In $(m)^2$ both primes over $\ell$ have exponent two. Coprimality forces the entire exponent at $\pp_\ell$ to occur in $(\gamma)$. Consequently
\[
 (\gamma)=\mathfrak b^2,\qquad
 \mathfrak b=\prod_{\ell\mid m}\pp_\ell,\qquad \Norm\mathfrak b=m.
\]
The ideals $\mathfrak b,\bar{\mathfrak b}$ differ because $m>1$. Their classes coincide since $[\mathfrak b]^2=1$. Hence $D_*\in\T_m$.

For the assertion about primes, take the ring class field of $\OO_{D_*}$. Its Galois group over $\Q$ has order $2h(D_*)$, and conjugation acts on the class group by inversion \cite[Section 2]{Voight}. The element corresponding to $[\mathfrak b]$ is fixed by inversion and commutes with the class group. It forms a singleton conjugacy class. Chebotarev gives density $1/(2h(D_*))$ for the associated rational primes. Outside the finite set dividing $mD_*$, they split in the quadratic field with prime ideal class $[\mathfrak b]$. As $L_{D_*,m}([\mathfrak b])\ge2$, Theorem A assigns a contribution at least $h(D_*)$ to this order for every such prime. In particular omitting the extremal order can change the count for infinitely many degrees.

\end{proof}
\section{Variation of the last prime}\label{sec:mean}
All densities below are natural densities relative to the rational primes.

\paragraph{Expectation and variance over the primes.}
Let $m\geq 1$ be a fixed squarefree integer.
For the arithmetic correction $C_m(q)$, we define
its limiting expectation over the rational primes by
\[
 \mathbb{E}(C_m)
 =
 \lim_{X\to\infty}
 \frac{1}{\pi(X)}
 \sum_{\substack{q\leq X\\
                 q\ {\rm prime}\\q\nmid m}}
 C_m(q),
\]
where $\pi(X)$ denotes the prime-counting function.

Similarly, its limiting variance is defined by
\[
 \operatorname{Var}(C_m)
 =
 \lim_{X\to\infty}
 \frac{1}{\pi(X)}
 \sum_{\substack{q\leq X\\
                 q\ {\rm prime}\\q\nmid m}}
 \left(C_m(q)-\mathbb{E}(C_m)\right)^2.
\]

Since $C_m(q)$ takes only finitely many values,
the existence of the corresponding natural densities,
established in Theorem~C below, implies the existence
of both limits.
\begin{avg}
Fix a squarefree $m\ge1$. With $\pi(X)$ the number of primes up to $X$,
\[
 \boxed{\lim_{X\to\infty}\frac1{\pi(X)}
  \sum_{\substack{q\le X\ {\rm prime}\\q\nmid m}} C_m(q)
 =\frac12\sum_{D\in\T_m}
 \left(\sum_A L_{D,m}(A)-\#\{A:L_{D,m}(A)>0\}\right).}
\]
Each value of $C_m(q)$ has a natural density among primes.
\end{avg}
\begin{proof}
Fix $D\in\T_m$. Write $K=\Q(\sqrt D)$, let $R$ be the ring class field of conductor $f_D$, and put $G=\Pic(\OO_D)$. By ring class field theory \cite[Section 2]{Voight}, the Artin map identifies $G$ with $\Gal(R/K)$. The group over $\Q$ is generated by this abelian subgroup and complex conjugation $\iota$ with
\[
 \iota^2=1,\qquad \iota A\iota^{-1}=A^{-1}\quad(A\in G).
\]
In particular $[R:\Q]=2h(D)$. This description applies to nonmaximal orders as well. We omit primes dividing $m$ or any discriminant in the finite set $\T_m$. Deleting finitely many primes changes averages of bounded quantities by a term tending to zero.

For $q$ unramified, the Frobenius conjugacy class restricts to the identity on $K$ exactly when $q$ splits there. Such a conjugacy class lies in $G$. For either choice of $\qq$ above $q$ it consists of
\[
 \{A,A^{-1}\},\qquad A=[\qq].
\]
This follows because $G$ is abelian and conjugation outside the subgroup acts by inversion. The use of the inverse Artin convention would give the same set. An inert prime contributes zero by Theorem A.

Define $b(A)=(L_{D,m}(A)-1)_+$. Conjugation of ideals shows $b(A)=b(A^{-1})$. Let $\mathcal P$ be the set of inversion orbits in $G$. For $P\in\mathcal P$ choose $A_P\in P$. Chebotarev gives density $|P|/(2h(D))$ for the primes with orbit $P$. The contribution of the order to the mean is consequently
\[
\begin{aligned}
 \sum_{P\in\mathcal P}
 \frac{|P|}{2h(D)}\,h(D)b(A_P)
 &=\frac12\sum_{A\in G} b(A)\\
 &=\frac12\left(\sum_{A\in G}L_{D,m}(A)
             -\#\{A\in G:L_{D,m}(A)>0\}\right).
\end{aligned}
\]
The first line includes the singleton orbits, each of which has half the density of a two-element orbit. The second uses $(j-1)_+=j-\ind_{\{j>0\}}$ for nonnegative integers. Summing over the finite set of orders proves the mean formula.

For the last assertion let $R_{\rm all}$ be the compositum of the ring class fields just used, taking $\Q$ for the empty compositum. It is finite and Galois over $\Q$. On its Galois group, restrict an element to each field and assign the value zero for a nontrivial restriction to the quadratic subfield, and $h(D)b(A)$ otherwise. Add these values to define a function $c$. The calculation above shows that $c$ is invariant under conjugation. For every integer $j$ the set $c^{-1}(j)$ is a union of conjugacy classes, and the density is
\[
 \frac{\#c^{-1}(j)}{[R_{\rm all}:\Q]} .
\]
This argument uses no independence hypothesis. In particular linearity of the mean does not justify multiplying individual probabilities for the joint law.
\end{proof}

For $m>1$ Theorem B supplies at least one repeated class, so the mean is at least $1/2$. For $m=1$ the sole ideal of norm one is the unit ideal, hence the correction vanishes. The finite sums for $m=2,3,6,10,30$ give means $1,5/2,7/2,15/2,18$, respectively.

%\section{Seven quadratic forms for degree six times a prime}
\section{Explicit classification for degree $6q$}
The choice $m=6$ is motivated by the fact that
six is the smallest squarefree composite integer.
Consequently, the family of degrees $6q$, with
$q>3$ prime, provides a natural setting for studying
self-quotients of squarefree degree involving three
distinct prime factors.

Although Theorems~A--C apply to arbitrary squarefree
$m$, the case $m=6$ is particularly suitable for an
explicit investigation of the correction term.
Indeed, the corresponding collection of quadratic
orders is sufficiently small to permit a complete
calculation, while exhibiting nonabelian class fields,
nontrivial field intersections and statistical
dependence between representation conditions.
Write $I_D(q)$ for the indicator that $q\nmid D$ and $q$ is represented by the repeated form in the third column of Table~1 in the row indexed by $D$. The notation $[a,b,c]$ means $ax^2+bxy+cy^2$.
\begin{six}
For primes $q>3$,
\[
 N_1(6q)=W(6q)+\tfrac12h(-24q)-\sum_{D\text{ in Table 1}}h(D)I_D(q).
\]
Here $W(30)=61$ and $W(6q)=12q$ for $q\ge7$. The correction has prime mean $7/2$. 
\end{six}
\begin{table}[htbp]\centering
\caption{Repeated classes among ideals of norm six. Each class in the third column occurs twice.}
\begin{tabular}{rrrr}\hline
$D$&$h(D)$&Repeated reduced form&Other classes, each once\\\hline
$-8$&1&$[1,0,2]$&none\\
$-15$&2&$[1,1,4]$&none\\
$-20$&2&$[1,0,5]$&none\\
$-23$&3&$[1,1,6]$&$[2,\pm1,3]$\\
$-95$&8&$[5,5,6]$&$[4,\pm1,6]$\\
$-119$&10&$[6,5,6]$&$[5,\pm1,6]$\\
$-143$&10&$[6,1,6]$&$[6,\pm5,7]$\\\hline
\end{tabular}
\end{table}
\begin{proof}
\emph{The discriminant sieve.}
By Theorem A a repeated class gives an element of norm $d^2$ with $d=2,3$ or $6$. The element constructed there has nonzero trace. Conjugation and multiplication by $-1$ allow positive trace and positive imaginary part. Thus it suffices to test
\[
 1\le t<2d,\qquad u^2\mid 4d^2-t^2,\qquad
 D=\frac{t^2-4d^2}{u^2}.
\]
An integral quotient is retained only when $D\equiv0,1\pmod4$ and
\[
 \gcd\left(u,\frac{t-u\epsilon_D}{2}\right)=1,\qquad
 (f_D,6)=1 .
\]
For the last condition one can test $D$ alone. The inclusion $\ell\mid f_D$ is equivalent to $D/\ell^2$ being an order discriminant. Indeed $D=f_D^2D_K$, and dividing by $\ell^2$ either gives the order of conductor $f_D/\ell$ or would contradict uniqueness of the field discriminant in this decomposition.

The following list gives every surviving triple $(t,u,D)$. The middle column lists $4d^2-t^2$ in order of increasing positive $t$, so the square divisors can be checked directly.
\begin{center}\small
\begin{tabular}{cll}\hline
$d$&Values to test&Surviving triples\\\hline
2&$15,12,7$&$(1,1,-15),(3,1,-7)$\\
3&$35,32,27,20,11$&$(1,1,-35),(2,2,-8)$\\
 &&$(4,1,-20),(5,1,-11)$\\
6&$143,140,135,128,119,108,$&$(1,1,-143),(5,1,-119)$\\
 &$95,80,63,44,23$&$(7,1,-95),(11,1,-23)$\\\hline
\end{tabular}
\end{center}
For example, at $d=3,t=2$ the value $32$ gives $u=1,2,4$. The first choice gives a conductor divisible by two, the last gives invalid discriminant $-2$, and the middle choice gives the primitive coordinates $(1,2)$ at $-8$. At $d=6,t=4$ the same discriminant occurs with $u=4$, but $(2,4)$ is imprimitive. Such cases explain the need for the coordinate gcd test.

For $D=-7$ the prime three is inert, since $-7\equiv2\pmod3$. For $D=-11,-35$ the prime two is inert since both discriminants are $5$ modulo eight. None of these three orders has an ideal of norm six. For each of the seven remaining discriminants we now reduce
\[
 [6,b,(b^2-D)/24],\qquad 0\le b<12,\qquad b^2\equiv D\pmod{24}.
\]
\emph{Why the list counts ideals.}
Suppose $m$ is squarefree and $(m,f_D)=1$. An ideal $I$ of norm $m$ is a product of distinct prime ideals of residue degrees one. By the Chinese remainder theorem the natural homomorphism
\[
 \Z/m\Z\longrightarrow\OO_D/I\simeq
 \prod_{\ell\mid m}\mathbb F_\ell
\]
is an isomorphism. The image of $\omega_D$ is a residue $r$ satisfying $r^2-\epsilon_D r+q_D\equiv0\pmod m$. Conversely, any such residue defines a surjective evaluation map from $\OO_D$ to $\Z/m\Z$ with kernel $(m,\omega_D-r)$. Distinct residues give distinct kernels because the map on integers is fixed.

Set $b=2r-\epsilon_D$ modulo $2m$. Then
\[
 b^2-D=4(r^2-\epsilon_Dr+q_D).
\]
Conversely a solution $b$ has the required parity and recovers $r=(b+\epsilon_D)/2$ modulo $m$. No division by two in $\Z/m\Z$ is required. Since $\omega_D-r=(-b+\sqrt D)/2$, Proposition 2.1 gives the stated form. It is primitive: a prime dividing all coefficients would divide $m$ and make the quotient of the discriminant by its square another order discriminant, contrary to $(m,f_D)=1$.

\emph{Checking the reductions.}
In the next display $b$ runs through representatives in $[0,12)$. The last column gives the residues leading to the repeated class in Table~1.
\begin{center}
\begin{tabular}{rcc}\hline
$D$&All admissible $b$&Repeated class\\\hline
$-8$&$4,8$&$4,8$\\
$-15$&$3,9$&$3,9$\\
$-20$&$2,10$&$2,10$\\
$-23$&$1,5,7,11$&$1,11$\\
$-95$&$1,5,7,11$&$5,7$\\
$-119$&$1,5,7,11$&$5,7$\\
$-143$&$1,5,7,11$&$1,11$\\\hline
\end{tabular}
\end{center}
For clarity, the substitutions used in this small table are
\[
 [a,b,c]\mapsto [a,b+2ja,c+jb+j^2a],\qquad
 [a,b,c]\mapsto[c,-b,a].
\]
The first, with $j=\lfloor(a-b)/(2a)\rfloor$, puts the middle coefficient in $(-a,a]$. If $c<a$, use the second substitution and repeat. Each such exchange strictly decreases the positive leading coefficient. When $a=c$ choose the nonnegative sign for $b$ by the second substitution.

For example, at $D=-95$ the residues $5,7$ give $[6,5,5]$ and $[6,7,6]$. The latter translates to $[6,-5,5]$. Exchanging the outer entries produces $[5,-5,6]$ and $[5,5,6]$, which agree after the boundary identification. The remaining residues $1,11$ give $[4,-1,6]$ and $[4,1,6]$, inequivalent because both roots are interior points. The same operations give the other rows. For the class numbers the reduction bounds of Section 2 yield the following counts by leading coefficient. A zero means that no primitive reduced form occurs.
\begin{center}\small
\begin{tabular}{r|rrrrrr|r}\hline
$D\backslash a$&1&2&3&4&5&6&$h(D)$\\\hline
$-8$&1&0&0&0&0&0&1\\
$-15$&1&1&0&0&0&0&2\\
$-20$&1&1&0&0&0&0&2\\
$-23$&1&2&0&0&0&0&3\\
$-95$&1&2&2&2&1&0&8\\
$-119$&1&2&2&2&2&1&10\\
$-143$&1&2&2&2&0&3&10\\
\hline
\end{tabular}
\end{center}
There are no larger leading coefficients because $\sqrt{143/3}<7$.

\emph{Passage to prime representations.}
Each repeated class is self-inverse. Its displayed representative has $b=0$, $a=b$ or $a=c$, so replacing $b$ by $-b$ preserves the proper class by the boundary substitutions above. For $q\nmid D$ a representation of $q$ is primitive, because a common factor of its two coordinates would have its square dividing $q$. Extend the coordinate vector to a unimodular basis using B\'ezout's identity. The transformed form has leading coefficient $q$, hence corresponds to a prime ideal of norm $q$. Conversely a form with leading coefficient $q$ represents $q$ at $(1,0)$, and representation is invariant under the change of basis. As the distinguished class is self-inverse, either prime above a split $q$ gives the same test.

In the split case the repeated class contributes $2-1=1$ before multiplication by $h(D)$. All other classes have multiplicity at most one. For a ramified $q$, the multiplicity is at most two and the ramified expression in Theorem A vanishes. This explains the exclusion of $q\mid D$ in the definition of $I_D$, including the small primes in the statement.

Since $-6q\equiv2\pmod4$ the only term in $S(6q)$ is $h(-24q)$. For $q=5$ the divisors above $\sqrt{30}$ are $6,10,15,30$ and sum to $61$. For $q\ge7$ we have $W(6q)=q(1+2+3+6)=12q$. Finally every row has one repeated class of multiplicity two, hence contributes $(2-1)/2=1/2$ to the mean by Theorem C. Summing gives $7/2$.

\end{proof}
At $q=5$ none of the seven indicators is one, so the formula gives $61+h(-120)/2=63$. At $q=11$ only $[1,0,2]$ contributes, through $11=3^2+2$. Thus $N_1(66)=132+4-1=135$.

\section{Congruence prediction and the distribution law}\label{sec:law}
\subsection{Optimal prediction of parity}
\begin{parity}
For every positive integer $M$ and every map $f:(\mathbb Z/M\mathbb Z)^\times\to\{0,1\}$, the relative natural density among primes of
\[
 f(q\bmod M)\ne C_6(q)\bmod 2
\]
exists and is at least $1/6$. The bound is optimal. In particular any rule that predicts the entire correction from a fixed residue class has error density at least $1/6$.
\end{parity}
\begin{proof}
By Theorem D, the only odd coefficients of the seven indicators are $1$ and $3$. Thus
\[
 C_6(q)\equiv I_{-8}(q)+I_{-23}(q)\pmod2 .
\]
The class number of $-8$ is one, so for odd $q$ its principal form represents $q$ exactly when $q$ splits in $\Q(\sqrt{-2})$. The supplementary laws of quadratic reciprocity give
\[
 I_{-8}(q)=\ind_{\{q\bmod8\in\{1,3\}\}} .
\]
The other form is principal as well, but has discriminant of class number three. Put $K=\Q(\sqrt{-23})$ and let $H$ be its Hilbert class field. For $q\ne23$ the event $I_{-23}(q)=1$ is complete splitting in $H$. Indeed $q$ must split in $K$ and a prime above it must have trivial ideal class. By the Artin isomorphism the latter condition is trivial Frobenius over $K$. Conversely complete splitting implies both conditions.

The group $\Gal(H/K)$ has order three. Conjugation acts by inversion, which is nontrivial in this group. Hence $\Gal(H/\Q)$ is the semidirect product of a cyclic group of order three by an involution acting by inversion, and is isomorphic to $S_3$. Its commutator subgroup is the subgroup of order three. By Galois correspondence $K$ is therefore the largest subfield of $H$ abelian over $\Q$.

Fix $M$ and put $m_0=\operatorname{lcm}(M,8,23)$ and $F=\Q(\zeta_{m_0})$. The quadratic Gauss sum for $23$ has square $-23$, hence
\[
 K\subseteq\Q(\zeta_{23})\subseteq F .
\]
The intersection $H\cap F$ is abelian over $\Q$ since $F/\Q$ is abelian, and the preceding maximality gives $H\cap F=K$. We may ignore the finitely many primes dividing $m_0$. An original prediction modulo $M$ pulls back to one modulo $m_0$. A lower bound valid for every rule with the extra information is thus also valid for the original rule.

Fix $\sigma\in\Gal(F/\Q)$, corresponding to one reduced residue class modulo $m_0$. The compatible elements above it in $\Gal(HF/\Q)$ are exactly the pairs
\[
 (\tau,\sigma),\qquad \tau\in\Gal(H/\Q),\qquad \tau|_K=\sigma|_K.
\]
To see surjectivity, restriction is injective into this set of pairs when all $\sigma$ vary. There are $3[F:\Q]$ pairs, equal to $[HF:\Q]$ by the intersection formula. For each fixed $\sigma$ all three lifts form a conjugation-stable set, since the cyclotomic factor is abelian. Events defined by complete splitting are also conjugation invariant. Chebotarev therefore computes their conditional probabilities by counting lifts, even though a single three-cycle need not constitute a conjugacy class.

If $\sigma|_K$ is nontrivial, no lift has $\tau=1$. If $\sigma|_K=1$, the three choices are the identity and the two three-cycles. Only the identity gives $I_{-23}=1$. The first indicator $I_{-8}$ is constant within the chosen residue class. Thus the conditional distribution of the parity is
\[
\begin{array}{c|cc}
 & C_6\equiv I_{-8}& C_6\not\equiv I_{-8}\\ \hline
 \sigma|_K\ne 1 & 1 & 0\\
 \sigma|_K=1 & 2/3 & 1/3 .
\end{array}
\]
All congruences in the table are modulo two. In the second row either choice of a fixed bit incurs error at least $1/3$. Exactly half the cyclotomic elements restrict trivially to the quadratic field $K$, since the restriction map is onto. The overall error is at least $(1/2)(1/3)=1/6$. The prediction $I_{-8}$ realizes the better choice in both rows and uses only modulus eight. Thus the bound is sharp across all fixed moduli.

For a predictor of the full integer value, reducing its answer modulo two gives a parity predictor. Every parity error is already an error of the original rule. Existence of the density for the full error event follows by adjoining $F$ to the compositum from Theorem C and applying Chebotarev to the subset on which the rule and the correction differ.
\end{proof}

In particular $C_6(q)$ cannot be a function of $q$ modulo a fixed integer even after finitely many exceptions. Optimality here concerns parity alone.

\subsection{The joint law}
\begin{distlaw}
For $B_{d,w}(z)=1+(z^w-1)/d$ one has
\[
 \sum_{a=0}^{36}\operatorname{dens}\{q:C_6(q)=a\}z^a
 =B_{2,1}(z)B_{6,3}(z)B_{20,10}(z)^2\,
 \frac{1+B_{2,2}(z)^2B_{8,8}(z)}2 .
\]
\end{distlaw}

\subsection{Field intersections}
Let $K_D=\Q(\sqrt D)$ and let $H_D$ be its Hilbert class field. Every $D$ in the table is fundamental. The extension $H_D/\Q$ is Galois of degree $2h(D)$ and complex conjugation acts on the class group by inversion. The event $I_D=1$ specifies a single central element, because the class is self-inverse. We use the form--Frobenius correspondence and genus theory as in \cite[Propositions 2.4 and 2.9, Corollary 2.10]{Voight}.

\begin{fieldstep}
Put $F=\Q(\sqrt5)$ and $L=H_{-8}H_{-15}H_{-20}$. Then
\[
 L=\Q(\sqrt{-2},\sqrt{-3},i,\sqrt5),\quad [L:\Q]=16,
 \qquad L\cap H_{-95}=F.
\]
The compositum of all seven fields has degree $307200$ over $\Q$.
\end{fieldstep}
\begin{proof}
\emph{The three smallest fields.}
Since $H_D/K_D$ is unramified at finite primes, any rational prime ramifying in $H_D$ must divide $D$. We shall use this observation also for composita. For fundamental $D$ the genus field is obtained by adjoining the square roots of the prime discriminants in the factorization of $D$. It is the maximal subfield of $H_D$ abelian over $\Q$ \cite[Proposition 2.9 and Corollary 2.10]{Voight}. To see the group-theoretic reason for maximality, write $A=\Gal(H_D/K_D)$ and let $\iota$ be complex conjugation. The commutators with $\iota$ have the form
\[
 \iota a\iota^{-1}a^{-1}=a^{-2}\qquad(a\in A).
\]
Since $A$ is abelian and the quotient by $A^2$ has trivial inversion action, the commutator subgroup is exactly $A^2$. The genus field is the fixed field of these squares.

The first row has class number one. In the next two rows the class group has order two and its squares are trivial. The decompositions $-15=(-3)5$ and $-20=(-4)5$ therefore give
\[
 H_{-8}=\Q(\sqrt{-2}),\qquad
 H_{-15}=\Q(\sqrt{-3},\sqrt5),\qquad
 H_{-20}=\Q(i,\sqrt5).
\]
These equalities account for the intersection already present between the last two fields. To compute the degree of their compositum with $H_{-8}$, suppose
\[
 (-2)^a(-3)^b(-1)^c5^d\in\Q^{\times 2},
 \qquad a,b,c,d\in\{0,1\}.
\]
Valuations at $2,3,5$ force $a=b=d=0$, after which positivity forces $c=0$. The four square classes are independent. Hence $L$ has degree $2^4=16$ and all choices of signs on the four square roots occur. It is unramified outside $2,3,5$.

\emph{The intersection at discriminant $-95$.}
Since $L/\Q$ is abelian, its intersection with $H_{-95}$ is contained in the maximal abelian subfield of $H_{-95}$. The factorization $-95=5(-19)$ identifies that subfield as $\Q(\sqrt5,\sqrt{-19})$. Both $L$ and $H_{-95}$ contain $F=\Q(\sqrt5)$. We obtain the inclusions
\[
 F\subseteq L\cap H_{-95}\subseteq F(\sqrt{-19}).
\]
The upper field is quadratic over $F$, so there are only two possibilities. Equality with the upper field would put $\Q(\sqrt{-19})$ inside $L$. This is impossible because $19$ ramifies in that quadratic field and is unramified in $L$. The intersection is exactly $F$. As $h(-95)=8$, the compositum formula gives
\[
 [LH_{-95}:\Q]=\frac{16\cdot(2\cdot8)}2=128.
\]

\emph{Successive intersections with the whole compositum.}
Adjoin the other three Hilbert class fields in the order $-23,-119,-143$. The finite primes which can ramify in the field being adjoined are, respectively,
\[
 \{23\},\qquad \{7,17\},\qquad \{11,13\}.
\]
Each set is disjoint from the union of the preceding sets, beginning with $\{2,3,5,19\}$. This union bounds the ramification of the whole preceding compositum, because a compositum of extensions unramified at a prime remains unramified there, as is seen after completion.

If $E$ denotes the preceding compositum, every prime ramifying in $E\cap H_D$ would ramify both in $E$ and in $H_D$. Thus the intersection is unramified at every finite prime of $\Q$. Its absolute discriminant has absolute value one, and Minkowski's discriminant bound forces the intersection to be $\Q$. This argument at each stage is stronger than checking pairwise intersections of individual fields.

All fields involved are Galois over $\Q$. At each of these three steps the degree is consequently multiplied by the entire degree of the field adjoined. Using Table~1 gives
\[
 128\cdot6=768,\qquad
 768\cdot20=15360,\qquad
 15360\cdot20=307200 .
\]
The restriction map at each step is also an isomorphism onto the direct product of the preceding group with the new group, by injectivity and the equality of orders.

\end{proof}

\subsection{Counting compatible Frobenius elements}
\begin{proof}[Proof of Theorem F]
Chebotarev gives the density of each union of conjugacy classes by its fraction of group elements. All the indicator tests used below are conjugacy invariant. The restriction map identifies $\Gal(LH_{-95}/\Q)$ with
\[
 \{(\sigma,\tau)\in\Gal(L/\Q)\times\Gal(H_{-95}/\Q):
                    \sigma|_F=\tau|_F\}.
\]
The restriction map is injective because the two subfields generate their compositum. For each $\sigma$ there are eight possible $\tau$, since $\Gal(H_{-95}/F)$ has order eight. Hence the displayed set has $16\cdot8=128$ elements, which is the degree in Lemma 11.1. This proves surjectivity. In the uniform count of group elements every $\sigma$ therefore occurs equally often.

Write $x,y,z_0,t$ for the signs of $\sigma$ on $\sqrt{-2},\sqrt{-3},i,\sqrt5$, respectively. Independence of the square classes shows that these are four independent fair signs. Conditional on $t$, each of the eight sign choices for $x,y,z_0$ can be paired with exactly the same eight choices of $\tau$. The latter choices are uniform in the fibre above $t$.

The $-8$ event is $x=+1$. The repeated forms for $-15$ and $-20$ are principal, so their events are complete splitting in their respective Hilbert class fields. The descriptions in Lemma 11.1 translate these conditions into $t=y=+1$ and $t=z_0=+1$.

It is essential to locate the distinguished element for $-95$ in the correct fibre. Its form satisfies
\[
 5X^2+5XY+6Y^2\equiv Y^2\pmod5 .
\]
An unramified prime represented by this form is therefore a nonzero square modulo five. Quadratic reciprocity shows that it splits in $F$. The central conjugacy class corresponding to this form occurs for a positive density of primes by Chebotarev. Its restriction to $F$ must therefore be the identity. Exactly one of the eight elements over $t=+1$ is this distinguished element, and none over $t=-1$ is.

To obtain the polynomial, a variable taking value $w$ with probability $1/d$ and zero otherwise contributes $(1-1/d)+z^w/d=B_{d,w}(z)$. The sign $x$ supplies the factor $B_{2,1}(z)$, independently of the remaining choices. Let $Y=2I_{-15}+2I_{-20}+8I_{-95}$. The conditional counts just obtained give
\[
 \mathbb E(z^Y\mid t=-1)=1,\qquad
 \mathbb E(z^Y\mid t=+1)=B_{2,2}(z)^2 B_{8,8}(z).
\]
For the second equality the three tests depend on separate choices, namely $y$, $z_0$ and the element $\tau$ in the fibre. Averaging the two expressions, each with probability $1/2$, and including the $-8$ event yields
\[
 B_{2,1}(z)\frac{1+B_{2,2}(z)^2B_{8,8}(z)}2.
\]
For each of $D=-23,-119,-143$ a single central element is selected out of $2h(D)$ elements. The direct product description at the end of Lemma 11.1 makes these choices independent of one another and of the preceding four tests. Their weights are $3,10,10$ and their denominators are $6,20,20$, respectively. Multiplication by $B_{6,3}(z)B_{20,10}(z)^2$ gives the asserted polynomial. Its coefficients are densities because the level sets of the correction are conjugation invariant. The largest possible exponent is the sum of the seven weights, namely $36$.
\end{proof}

%%new
\paragraph{Moments of the generating polynomial.}
Let $P(z)$ denote the probability generating
polynomial of Theorem~F. Since
\[
 P(z)=\sum_{a=0}^{36}\delta_a z^a,
 \qquad
 \delta_a=\operatorname{dens}\{q:C_6(q)=a\},
\]
differentiation gives
\[
 P'(1)=\sum_{a=0}^{36}a\delta_a
      =\mathbb{E}(C_6)
\]
and
\[
 P''(1)=\sum_{a=0}^{36}a(a-1)\delta_a
       =\mathbb{E}(C_6^2)-\mathbb{E}(C_6).
\]
Consequently,
\[
 \operatorname{Var}(C_6)
 =P''(1)+P'(1)-P'(1)^2.
\]
Differentiating the factorization obtained
in Theorem~F yields
\[
 P'(1)=\frac72,\qquad P''(1)=\frac{53}{2}.
\]
It follows that
\[
 \mathbb{E}(C_6^2)=30
\]
and hence
\[
 \boxed{
 \mathbb{E}(C_6)=\frac72,\qquad
 \operatorname{Var}(C_6)=\frac{71}{4}.
 }
\]
\paragraph{Independent moment check.}

We now recover these two moments directly from
the individual representation indicators and
their pairwise covariances.

Put $X_D=h(D)I_D$. Each event has probability $1/(2h(D))$, irrespective of the dependencies among rows. Hence
\[
 \mathbb E X_D=\frac12,\qquad
 \mathbb E X_D^2=\frac{h(D)}2,\qquad
 \operatorname{Var}X_D=\frac{h(D)}2-\frac14 .
\]
Since the class numbers sum to $36$, summing the seven variances gives $18-7/4=65/4$. For distinct $D,E$ in $\{-15,-20,-95\}$, conditional independence given $t$ yields
\[
\begin{aligned}
 \mathbb E(X_DX_E)
 &=\tfrac12(0\cdot0)+\tfrac12(1\cdot1)=\tfrac12,\\
 \operatorname{Cov}(X_D,X_E)&=\tfrac12-\tfrac14=\tfrac14 .
\end{aligned}
\]
Indeed each conditional mean is zero at the negative sign and one at the positive sign, including $8\cdot(1/8)$ for $-95$. All other covariances vanish. There are three unordered pairs in this dependent triple, and each occurs twice in the variance of the sum. Therefore
\[
 \mathbb E C_6=7/2,\qquad
 \operatorname{Var} C_6=65/4+2\cdot3/4=71/4.
\]
For a direct check of the two extremes, when $x=-1$ the first event vanishes. At $t=-1$ all of the $2\cdot2\cdot8=32$ choices of $y,z_0,\tau$ give no further contribution. At $t=+1$ there is one allowed pair of negative signs and seven admissible choices of $\tau$. Thus $39$ elements of the group of order $128$ give zero. In the other three fields the distinguished elements must all be avoided, giving
\[
 39\cdot5\cdot19^2=70395,\qquad
 \frac{70395}{307200}=\frac{4693}{20480}.
\]
At the opposite extreme all signs must be positive, the distinguished element over $F$ is forced, and each remaining field has exactly one permissible element. All these conditions are compatible by the restriction calculation. Hence the probability at $36$ is $1/307200$.

\section{Numerical verification}\label{sec:checks}
\subsection{Direct enumeration and the finite correction}
We implemented two procedures to check Theorem~A. The first computes $N_1(s)$ by summing $h(D)$ over the distinct order discriminants obtained from $t^2-Du^2=4s$ with $u>0$. The second evaluates the correction using the ideal-class multiplicities obtained by reducing the forms
\[
 \left[m,b,\frac{b^2-D}{4m}\right],\qquad
 b\bmod 2m,\quad b^2\equiv D\pmod{4m}.
\]
Within each implementation the two procedures use the same routine for counting reduced primitive positive definite forms. We also checked the multiplicity-one term and the full weighted sum in Lemma~8.1.

For precision, in the first procedure we loop over the nonnegative integers $t\le\lfloor\sqrt{4s-1}\rfloor$. For each $t$ we factor $4s-t^2$ and retain positive $u$ with $u^2\mid 4s-t^2$ and valid discriminant $D=(t^2-4s)/u^2$. If $B_D$ denotes the resulting counter for $D$, the increment is one at $t=0$ and two otherwise. The quantities compared are
\[
\begin{aligned}
 N_{\rm direct}&=\sum_{B_D>0}h(D),&
 R_D(s)&=B_D/w_D,\\
 S_{\rm direct}&=\sum_{B_D=w_D}h(D),&
 2W_{\rm direct}&=\sum_{B_D>0}h(D)B_D/w_D .
\end{aligned}
\]
In particular dividing by $w_D$ occurs after collecting all traces for the same discriminant. Dividing the individual increments could produce fractions at exceptional orders. We checked integrality, the allowed multiplicities in Lemma 8.1 and the two identities $S_{\rm direct}=S(s)$ and $W_{\rm direct}=W(s)$.

In the second procedure we build $\T_m$ using the norm-$d^2$ sieve for all $d>1$ dividing $m$, followed by the norm-$m$ reduction test of Section 10. Only classes occurring at least twice are relevant. For each order we distinguish ramification from divisibility of the conductor before counting the primes above $q$. An empty list of prime ideals gives zero, and in the split case the two classes have equal multiplicity by conjugation. After evaluating the correction we test the integral identity
\[
 2N_{\rm direct}+2C_m(q)=2W(s)+S(s).
\]
Using twice the count avoids rounding any half-integer term. For fixed $s$ the leftmost count and both terms on the right are independent of the distinguished prime. This is the reason for repeating the comparison with different choices of $q$.

All 1214 squarefree integers $2\le s\le2000$ passed, comprising $303,563,302,46$ cases with respectively one, two, three and four prime factors.

\begin{center}
\begin{tabular}{rrrrrr}\hline
$s$&$W(s)$&$S(s)$&$C_m(q)$&$N_1(s)$&$\max_D R_D(s)$\\\hline
30&61&4&0&63&2\\
46&69&4&3&68&4\\
66&132&8&1&135&4\\
105&176&8&8&172&4\\
210&528&8&0&532&2\\
1330&2787&24&38&2761&6\\\hline
\end{tabular}
\end{center}
Here $q$ is the largest prime factor. At $s=1330$ the order $D=-31$ has positive traces $9,53,71$, with $u=13,9,3$, respectively. Both signs occur and $w_{-31}=1$, giving six subgroups on each of its three curve classes. The other excess multiplicities occur at $-559,-279,-136$, each with four subgroups. Hence the correction is $2\cdot3+16+12+4=38$.

All $158$ choices of the distinguished prime for squarefree degrees through $150$ were checked separately. For a second construction of the norm-six table, enumerate every reduced primitive form with $-143\le D<0$ and conductor coprime to six. Count the solutions of
\[
 (2ax+by)^2+|D|y^2=24a
\]
and divide by $2w_D$. To justify the division, let $I=\Z a+\Z\eta$ as in Proposition 2.1. The map $(x,y)\mapsto\beta=ax-\eta y$ identifies the representation equation with
\[
 \Norm(\beta)=a(ax^2+bxy+cy^2)=6a .
\]
Then $(\beta)I^{-1}$ is an integral ideal of norm six in the inverse class. Conversely if $J$ is such an ideal then $JI$ is principal and contained in $I$. Each of its generators gives a solution, and the generators are precisely one orbit of $2w_D$ elements under the units. Since conjugation preserves the norm, the inverse class and the original class have the same multiplicity.

For an explicit finite search, the displayed equation bounds $|y|$ by $\lfloor\sqrt{24a/|D|}\rfloor$. Test whether $24a-|D|y^2$ is a square $v^2$. For each distinct sign of $v$ retain $x=(v-by)/(2a)$ only if it is integral, counting zero just once when $v=0$. This computation recovers exactly the seven repeated classes from representations without first reducing the forms of leading coefficient six.

\subsection{Verification of the distribution}
We computed the exact distribution in two ways. First we expanded the generating polynomial of Theorem~F over the rationals. We then counted the $307\,200$ compatible choices of Frobenius elements described in Section~11.4, recording the correction for each choice.

We also computed the observed frequencies by two methods. The first enumerates integer pairs at which the seven forms take prime values, counting each prime at most once per form. The second uses a square root of $D$ modulo $q$, when one exists, to construct a form of leading coefficient $q$. We choose the middle coefficient to have the parity of $D$ and reduce the form. Either root suffices because the distinguished class is self-inverse. These computations test the seven-form expression. Direct counts of curve classes were confined to the range in Section~12.1.

More explicitly, when enumerating pairs for $Q=[a,b,c]$ up to a bound $X$, the identity $4aQ(x,y)=(2ax+by)^2+|D|y^2$ permits restriction to
\[
 0\le y\le\left\lfloor\sqrt{4aX/|D|}\right\rfloor,\qquad
 |2ax+by|\le\left\lfloor\sqrt{4aX-|D|y^2}\right\rfloor .
\]
Simultaneous negation preserves $Q$, so omitting negative $y$ loses no represented prime. Each prime is marked only once per row, regardless of the number of representations. In the modular computation the parity adjustment is possible because $q$ is odd. Replacing a square root $b$ by $b+q$ changes parity without changing its residue modulo $q$. Once $b\equiv D\pmod2$, the congruence $b^2\equiv D\pmod4$ combines with the congruence modulo $q$ to give $4q\mid b^2-D$. Thus the reduced form being tested is integral in every case.

All primes in the sample are unramified in the seven fields. For each integer $a$ the empirical count is the number of such primes for which the sum of the seven weighted indicators equals $a$. The table gives selected values. The exact column comes from the finite group calculation, independently of the size of the prime sample.

\begin{center}
\begin{tabular}{rrrr}\hline
$a$&Exact density&Decimal density&Count through $10^6$\\\hline
0&$4693/20480$&0.229150&17981\\
1&$4693/20480$&0.229150&18030\\
2&$2527/30720$&0.082259&6420\\
3&$39349/307200$&0.128089&10133\\
4&$13357/153600$&0.086960&6846\\
5&$17689/307200$&0.057581&4504\\
6&$2527/153600$&0.016452&1267\\
7&$2527/307200$&0.008226&660\\
8&$361/25600$&0.014102&1089\\\hline
\end{tabular}
\end{center}
The sample consists of $78\,489$ primes in the interval $29\leq q\leq 10^6$. The empirical mean is $3.49224732$, while the empirical mean squared deviation from the theoretical mean is $17.73645033$, in agreement with the theoretical values $7/2$ and $71/4$, respectively.

The computations were performed in Magma and Python using exact integer and rational arithmetic for the counts and theoretical probabilities. Both implementations reproduced all $37$ coefficients of the probability generating polynomial in Theorem~F and the corresponding observed frequencies.

The source code is available from the author upon request.

\clearpage
\section{Conclusion}
The norm-$m$ table separates the bounded correction from the varying class numbers in the count at $mq$. The extremal order shows why an absolute cutoff smaller than $4m^2-1$ would omit genuine repetitions. Each order contributes separately to the mean, whereas a distribution calculation must account for intersections of class fields. A natural further problem is to characterize the squarefree $m$ for which the entire correction is determined by congruences.

\subsection*{Declaration of AI Use}
During the preparation of this manuscript, the author used Google Gemini and OpenAI's ChatGPT for language polishing and  improving the exposition of certain proofs. 
All mathematical ideas, arguments, proofs, and Magma computations were independently verified by the author, who takes full responsibility for the content of this work.

\noindent Institute of Mathematics Simion Stoilow of the Romanian Academy and National University of Science and Technology Politehnica Bucharest, Romania.\\
\href{mailto:radu.gaba@imar.ro}{\texttt{radu.gaba@imar.ro}}
\end{document}